\documentclass[11pt]{amsart}
\usepackage[T1]{fontenc}
\usepackage{lmodern,amsmath,amssymb,amsthm}
\usepackage[hmargin=.75in,vmargin=.95in]{geometry}
\usepackage{array}
\usepackage[hidelinks]{hyperref}
\newtheorem{theorem}{Theorem}[section]
\newtheorem{lemma}[theorem]{Lemma}
\newtheorem{proposition}[theorem]{Proposition}
\newtheorem{corollary}[theorem]{Corollary}
\newtheorem*{supportreduction}{Finite-support reduction lemma}
\theoremstyle{definition}
\newtheorem{definition}[theorem]{Definition}
\newtheorem{example}[theorem]{Example}
\theoremstyle{remark}
\newtheorem{remark}[theorem]{Remark}
\newcommand{\R}{\mathcal R}
\newcommand{\K}{\mathcal K}
\newcommand{\N}{\mathbb N}

\newcommand{\rng}{\operatorname{rng}}
\newcommand{\acl}{\operatorname{acl}}
\newcommand{\dcl}{\operatorname{dcl}}
\title[Directed distance monoids and SOP]{Directed Distance Monoids: Definable Cuts, Quantifier Elimination, and the Strict Order Property}
\author{Karim Khanaki}
\address{Department of Science, Arak University of Technology, Arak, Iran}
\address{School of Mathematics, Institute for Research in Fundamental Sciences (IPM), Tehran, Iran}
\email{khanaki@arakut.ac.ir}
\email{khanaki@ipm.ir}
\date{December 24, 2026}
\begin{document}
\begin{abstract}
Let $\R$ be a nontrivial countable distance monoid. We classify the strict order property in the generic theory of directed $\R$-spaces and in every nonempty threshold reduct. All these reducts have FFSOP, IP and $\mathrm{TP}_2$. Starting from the named thresholds, form downward cuts by cut addition and residuals. Naming their distance predicates gives a definitional expansion with quantifier elimination, and NSOP holds exactly when no generated nonempty cut is closed under the monoid operation. We also characterize quantifier elimination in the original language. The proof uses finite-cell rounding via Dickson's lemma and iterated endpoint symmetry. The full generic theories of nonzero countable ordered abelian group cones are NSOP and eliminate quantifiers. For the lexicographic orthant $\mathbb N_0^k$ ($k\geq2$) with coordinatewise addition, the full generic theory has SOP despite the absence of positive idempotents; a nonempty threshold reduct is NSOP exactly when its thresholds span a one-dimensional rational subspace. In the finite-initial-segment and real-additive settings we obtain optimal quantitative elimination and, for the NSOP theories in the stated settings, finite SOP approximation preserving universal theories and relative non-finite axiomatizability. We also establish locality in the real-additive case.
\end{abstract}
\maketitle
\enlargethispage{3pt}

\section{Introduction}
The main result of this paper is an algebraic classification of definable strict orders in generic directed distance spaces and all their nonempty threshold reducts. The decisive obstruction is a nonempty additive cut generated by the named thresholds under cut addition and residuals. Such a cut need not be principal: positive idempotents alone therefore do not detect SOP. The classification also admits a formulation in terms of nonzero translations preserving a generated cut.
A definable strict partial order with an infinite chain yields FFSOP, but the converse can fail. Adler's 2008 example is the generic structure with irreflexive relations $R_n$ satisfying $R_m(x,y)\land R_n(y,z)\to R_{m+n}(x,z)$ \cite[slides 11--16]{Adler}; the separation of SOP from FFSOP is recorded by Conant \cite[Section 1.4]{ConantThesis} and discussed by Hanson \cite{Hanson}. The earlier note \cite{KhanakiAdler} reconstructs this example over $(\N_0,+)$ in directed-distance language. The present paper gives the general cut-theoretic classification for arbitrary countable distance monoids and all nonempty threshold reducts. We call the reduct to $\{R_1\}$ in the integer-valued example Adler's single-relation theory.

The literature on symmetric metrics includes the work of Delhomm\'e, Laflamme, Pouzet and Sauer \cite{DelhommeLaflammePouzetSauer} on distance sets and amalgamation, as well as the Ramsey expansions of generalized metric spaces studied by Hubi\v{c}ka, Kone\v{c}n\'y and Ne\v{s}et\v{r}il \cite{HubickaKonecnyNesetril}. Those results concern symmetric distances, not the strict-order classification for the directed spaces treated here. In this symmetric setting, Conant \cite[Definition 0.3]{ConantDist} and \cite{ConantNeo} develop generalized Urysohn spaces over distance monoids and characterize several dividing lines through algebraic properties of the monoid. In particular, in the symmetric Urysohn-monoid setting, the finitary strong order property (FSOP, in Conant's terminology) is absent \cite[Corollary 5.2]{ConantNeo}. Here we retain the ordered-monoid framework, but replace symmetry by a strong directedness axiom: between two distinct points, at most one directed distance is finite. This forces every finite-distance digraph to be acyclic, while still allowing generic finite configurations. It is this asymmetry that leads to the uniform occurrence of FFSOP and $\mathrm{TP}_2$ and to the classification below. The symmetric results do not by themselves establish these directed assertions. The two-edge array witness below is related to \cite[Examples 3.13 and 3.15]{Chernikov}, but our finite-distance graphs omit cycles of every length. Conant's symmetric quantifier-elimination criterion uses continuity of translations on the completed distance monoid \cite[Theorem 2.8]{ConantNeo}; the directed criterion below instead uses closure of named thresholds under sums and residuals. In the symmetric Urysohn-monoid setting (where quantifier elimination is assumed), the strong-order hierarchy is governed by Archimedean complexity \cite[Corollary 5.2 and Theorem 6.8]{ConantNeo}. In contrast, FFSOP is uniform here and SOP is governed by generated cuts.
\begin{definition}
Following \cite[Definition 0.1(2)]{ConantDist}, a \emph{distance monoid} is a linearly ordered commutative monoid $\R=(R,\oplus,\leq,0)$ with least element $0$, in which addition is monotone in each variable. Throughout, $R\ne\{0\}$ is countable. A special hypothesis, used only where explicitly stated, is that every initial segment $[0,r]$ is finite; we call this \emph{finite initial segments}. Write $R^+=R\setminus\{0\}$, and write $nr$ for the $n$-fold monoid sum of $r$ with itself ($0r=0$); this is iteration of $\oplus$, not multiplication in $R$. In particular $2r=r\oplus r$ and $2^qr$ is the $2^q$-fold sum.
\end{definition}
The finite-initial-segments hypothesis implies that $R$ is finite or has order type $\omega$. In fact the map $r\mapsto |[0,r]|$ is an order embedding into the positive integers. In this setting $e:=\min R^+$ exists. The main classification does not assume this hypothesis. Add a new largest absorbing element $\infty$ to $R$, even when $R$ already has a largest element. All finite sums of elements of $R$ remain in $R$; $\infty$ is distinct from every such element. A finite directed $\R$-space is a finite set with distances in $R\cup\{\infty\}$ satisfying the three axioms of Section~\ref{sec:spaces}. Its threshold language is $L_{\R}=\{R_r:r\in R^+\}$; $R_r(x,y)$ means $x\ne y$ and $d(x,y)\leq r$. We denote the generic structure by $M_{\R}$ and its theory by $T_{\R}$, once existence is established.

We use SOP for the \emph{strict} order property, and NSOP for its negation, not any of the properties NSOP$_n$. Equivalently SOP is the existence of a definable irreflexive transitive relation on finite tuples with an infinite chain; parameters are allowed. Indeed, proper inclusion of instances of a formula defines such an order, and upper cones of such an order give a strict chain of instances (see also \cite[Definition 2.65 and Observation 2.66]{Simon}, which uses the equivalent preorder formulation; take the strict part of that preorder). To see that parameters do not affect the implication to FFSOP, if $\rho(x,y;c)$ defines such an order, let $G(z)$ assert irreflexivity and transitivity of $\rho(x,y;z)$ on the entire tuple space (with any domain condition incorporated). Then $G(z)\land z=w\land\rho(x,y;z)$ on pairs $(x,z),(y,w)$ is a parameter-free strict order with an infinite chain. FFSOP means that a single parameter-free formula $\phi(x,y)$ on tuples of equal length admits an infinite forward clique, while every finite directed cycle for $\phi$ is inconsistent (repeated vertices allowed, so loops are excluded). This agrees with the convention of \cite{Hanson}; we use ``fully finitary'' where Conant's thesis uses ``fully finite'' \cite[Definition 1.4.2]{ConantThesis}. The classification concerns definable orders; a type-definable order in the dense case is discussed in the final section. We use the standard $\mathrm{TP}_2$ criterion: a formula $\phi(x;y)$ has $\mathrm{TP}_2$ if there is an array $(a_{ij})_{i,j<\omega}$ with uniformly $k$-inconsistent rows for some $k\geq2$, such that for each $f:\omega\to\omega$, the set $\{\phi(x;a_{i,f(i)}):i<\omega\}$ is consistent (cf. \cite{Chernikov}).

\medskip
\noindent\textbf{The unrestricted classification.}
For the following statement, let $\R$ be an arbitrary nontrivial countable distance monoid and $F\subseteq R^+$ be nonempty. A cut is a downward-closed subset of $R^+$ (never containing $\infty$). It is closed under $\oplus$ when $a,b\in I$ imply $a\oplus b\in I$. The principal cut is $I_r=\{u>0:u\leq r\}$. Let $\mathcal C_F$ be generated from the $I_r$ ($r\in F$) and $\varnothing$ by the operations
\begin{align*}
 I*J&=\{s>0:\exists a\in I\,\exists b\in J\ (s\leq a\oplus b)\},\\
 I\Rightarrow J&=\{s>0:\forall a\in I\ (s\oplus a\in J)\},\qquad I\ne\varnothing.
\end{align*}
The generated cuts need not be principal. See Section~\ref{sec:general-cuts} for their precise definability and the proof of the following theorem.
\begin{theorem}[Main classification]\label{thm:main-general}
The generic directed space over $\R$ exists. For each nonempty $F\subseteq R^+$:
\begin{enumerate}
\item The reduct $T_F=T_{\R}\upharpoonright L_F$ admits quantifier elimination after naming the distance predicates corresponding to $\mathcal C_F$, all definable in $L_F$.
\item The reduct has FFSOP and $\mathrm{TP}_2$, and hence IP. It is NSOP if and only if no nonempty cut in $\mathcal C_F$ is closed under $\oplus$.
\item The reduct eliminates quantifiers in $L_F$ itself if and only if $F$ is closed under $\oplus$ and each residual $I_r\Rightarrow I_s$ ($r,s\in F$) is empty or equals $I_t$ for some $t\in F$.
\end{enumerate}
In particular, for the full theory with quantifier elimination, NSOP is equivalent to absence of positive idempotents. Every nonzero countable ordered abelian group cone yields such an NSOP theory, without an Archimedean hypothesis. See Theorems~\ref{thm:cut-qe}, \ref{thm:general-sop} and Corollary~\ref{cor:cut-consequences}.
\end{theorem}
\medskip
\noindent\textbf{Quantitative and locality results.}
The next three theorems summarize the complementary results in Sections~\ref{sec:qe} and \ref{sec:approx-local}. Their qualitative assertions follow from Theorem~\ref{thm:main-general}; the quantitative, approximation and locality assertions require separate proofs.

\begin{theorem}[Finite initial segments]\label{thm:main}
Let $\R$ be a nontrivial distance monoid with finite initial segments, and let $e=\min R^+$. Then:
\begin{enumerate}
\item The class of finite directed $\R$-spaces is a Fra\"iss\'e class with strong amalgamation. Its generic theory $T_{\R}$ eliminates quantifiers and is the model completion of the universal directed-distance theory.
\item For every $r>0$, $R_r(x,y)$ witnesses FFSOP and $R_r(y,x)\land R_r(x,z)$ witnesses $\mathrm{TP}_2$; in particular the theory has IP.
\item The following are equivalent:
\begin{enumerate}
\item $T_{\R}$ is NSOP;
\item $T_{\R}\upharpoonright\{R_e\}$ is NSOP;
\item $R$ contains no positive idempotent;
\item for every $r\in R$, some $m\geq1$ satisfies $me>r$;
\item $\R$ is infinite and Archimedean, where Archimedean is used in the non-strict sense: for every $a,b>0$ some $n\geq1$ satisfies $b\leq na$.
\end{enumerate}
\item For $r>0$ and $q\geq0$, every formula of quantifier rank at most $q$ in the threshold language $L_{\leq r}$ is equivalent modulo $T_{\R}$ to a quantifier-free formula in $L_{\leq 2^qr}$. This bound is optimal in the threshold scale.
\item If $T_{\R}$ is NSOP, every nonempty finite threshold reduct of $T_{\R}$ is not finitely axiomatizable even relative to its universal theory. More precisely, it is a limit, in the space of complete theories in the reduct language, of theories of finite-monoid generic directed spaces with SOP in that reduct and with the same universal theory.
\end{enumerate}
\end{theorem}

The proofs of Theorem~\ref{thm:main} are given in Proposition~\ref{prop:fraisse}, Subsection~\ref{sec:tp2}, Theorems~\ref{thm:bound}, \ref{thm:main}(3), \ref{thm:axiom} and \ref{thm:nonfinite}. The following two results concern real additive group cones, where initial segments need not be finite. Full statements and proofs appear in Subsection~\ref{sec:additive}.

\begin{theorem}[Additive real distance sets]\label{thm:main-additive}
Let $G\leq(\mathbb R,+)$ be a nonzero countable additive subgroup, and let $R=G\cap[0,\infty)$. The generic directed $R$-space exists and its theory $T_R$ eliminates quantifiers, with the optimal radius bound $2^qr$ for formulas of rank at most $q$ using thresholds at most $r$. It is NSOP and has FFSOP, IP and $\mathrm{TP}_2$ at every positive threshold (with the witnesses in Theorem~\ref{thm:main}(2)). Every nonempty finite threshold reduct is a limit of SOP theories in that same finite language and with the same universal theory; hence it is not finitely axiomatizable even relative to its universal theory. See Theorem~\ref{thm:additive}.
\end{theorem}

\begin{theorem}[Locality and definability]\label{thm:main-locality}
For two such groups containing the same nonempty finite set of positive thresholds $F$, the corresponding theories agree on $L_F$. Moreover, if $H=\sum_{f\in F}\mathbb Z f$, the full generic theory over $H\cap[0,\infty)$ is a definitional expansion of this common reduct theory. In particular, single thresholds and finite sets of commensurable thresholds yield theories definitionally equivalent to Adler's single-relation theory. See Proposition~\ref{prop:additive-locality} and Corollary~\ref{cor:commensurable}.
\end{theorem}

The paper is organized as follows. Section~\ref{sec:spaces} constructs the generic directed spaces and establishes uniform FFSOP and $\mathrm{TP}_2$ witnesses (hence IP). Sections~\ref{sec:general-cuts} and \ref{sec:general-sop} contain the main arguments: quantifier elimination in the cut expansion, followed by the strict-order classification and its applications to concrete monoids. Section~\ref{sec:qe} develops quantitative elimination, explicit axioms and results on threshold reducts. Section~\ref{sec:approx-local} treats finite approximations, relative non-finite axiomatizability and locality for real additive distance sets. The final section discusses the relation to general FFSOP witnesses and further questions. The additional quantitative and approximation conclusions are confined to the settings specified in their statements.

The arguments below are self-contained apart from standard model-theoretic tools. Since Adler's unpublished 2008 note \cite{AdlerUnpublished} has not been available for comparison, Table~\ref{tab:contributions} describes the relation to accessible sources and makes no claim of historical priority over that note.

\begin{table}[htbp]
\caption{Relation to the accessible sources of Adler and Conant and to the earlier exposition; no claim of historical priority.}\label{tab:contributions}
\small\centering
\begin{tabular}{@{}>{\raggedright\arraybackslash}p{.32\linewidth}>{\raggedright\arraybackslash}p{.60\linewidth}@{}}
\hline
Source or result & Role in this paper\\ \hline
Adler \cite{Adler} & Integer-valued construction, composition law, and successive amalgamation idea.\\[3pt]
Conant \cite{ConantDist,ConantNeo} & Ordered distance-monoid framework and results for symmetric metrics; their cited classification results assume symmetry.\\[3pt]
Earlier note \cite{KhanakiAdler} & Integer-valued proofs of amalgamation, finite-radius QE and sharpness, direct NSOP, truncated-diagram axioms, and reachability/non-QE of the reduct. These arguments are generalized, not presented as wholly new methods; all proofs needed here are included.\\[3pt]
Established here & Under quantifier elimination, classification by idempotents; threshold witnesses and single-threshold QE criterion; finite-language SOP approximation preserving universal theories and relative non-finite axiomatizability. Subsection~\ref{sec:additive} extends these conclusions to additive real distance sets and identifies their finite threshold reducts through generated subgroups. Sections~\ref{sec:general-cuts} and \ref{sec:general-sop} give the unrestricted classification of SOP and original-language QE, including all threshold reducts, by cut operations; the lexicographic example shows why a nonprincipal cut may be necessary. The final section adds a translation-stabilizer reformulation, a sufficient group-boundary test, and a type-definable strict order in the dense case.\\ \hline
\end{tabular}
\end{table}

\section{Generic directed distance spaces}\label{sec:spaces}
\subsection{Strong amalgamation and the generic structure}
Throughout the general construction we assume only that $\R$ is a nontrivial countable distance monoid. The constructions in this section extend the integer-valued shortest-path construction in \cite[Section 2, especially Lemma 2.2]{KhanakiAdler} to the present monoid setting; the amalgamation argument is proved in full below.
\begin{definition}
A directed $\R$-space is a set $A$ equipped with $d:A^2\to R\cup\{\infty\}$ such that
\begin{align}
 d(x,y)=0&\iff x=y,\label{ax:zero}\\
 d(x,z)&\leq d(x,y)\oplus d(y,z),\label{ax:tri}\\
 x\ne y,\ d(x,y)<\infty&\implies d(y,x)=\infty.\label{ax:dir}
\end{align}
Let $\K_{\R}$ be the class of finite directed $\R$-spaces, identified with their $L_{\R}$-structures via the threshold relations.
\end{definition}
Every directed $\R$-space satisfies the following universal axioms
\begin{align}
 R_r(x,y)&\to R_s(x,y)\quad(0<r\leq s),\nonumber\\
 R_r(x,y)\land R_s(y,z)&\to R_{r\oplus s}(x,z)\quad(r,s>0),\label{eq:univ}\\
 &\neg R_r(x,x)\quad(r>0),\nonumber
\end{align}
(with universal closures). Denote this set of axioms by $U_{\R}$. In the finite-initial-segments case the converse holds: given a model of $U_{\R}$, set $d(x,x)=0$ and, for distinct $x,y$, take the least $r$ such that $R_r(x,y)$ holds if one exists, and $\infty$ otherwise. The least element exists by finite initial segments. Weighted transitivity proves the triangle inequality and excludes finite distances in both directions. The other triangle inequalities are immediate. In general a model of $U_{\R}$, or even of $T_{\R}$, may have pairs whose threshold data have no least positive radius. We therefore use actual $R$-valued distances only in the generic structure and in spaces constructed explicitly, and use threshold predicates in arbitrary models. Embeddings between actual directed $\R$-spaces in the full threshold language are precisely isometric embeddings, including preservation of $\infty$.

We use a weighted digraph construction. An edge is assigned a weight in $R^+$. The weight of a finite walk is the monoid sum of its edge weights. Associativity makes the weight independent of parenthesization, and commutativity makes the order of its summands irrelevant. Since $0$ is least and addition is monotone, sums are at least each summand; replacing a segment by one of no greater weight or removing a segment cannot increase the total. No cancellation or strict monotonicity is required. In a finite weighted acyclic digraph, set the distance between distinct vertices equal to the minimum of the weights of directed paths between them, or $\infty$ if there is no path; set the diagonal distance to zero. There are finitely many paths, so minima exist. Positivity of weights, concatenation of paths, and acyclicity establish \eqref{ax:zero}--\eqref{ax:dir}. Conversely, a directed space has an edge of weight $d(u,v)$ for each distinct pair with finite directed distance. This graph is acyclic: a nonempty directed cycle would yield finite distances in both directions along an edge by the triangle inequality, contradicting \eqref{ax:dir}. Its shortest-path distances recover the original distances by the triangle inequality.

To construct the generic space, we must be able to join two finite spaces over a common part without changing either of them. The natural way is to take the union of their weighted graphs and let paths determine the new distances. The point of the following lemma is that paths through the other space cannot shorten an old distance.

\begin{lemma}[Shortest-path amalgamation]\label{lem:amalg}
Suppose $A,B\in\K_{\R}$ agree on a common subspace $C=A\cap B$. The union of their weighted digraphs on $A\cup B$ is acyclic, and its shortest-path distance extends both original distances. In particular it is a strong amalgam. For $a\in A\setminus C$ and $b\in B\setminus C$,
\[
 d(a,b)=\min_{c\in C}\bigl(d_A(a,c)\oplus d_B(c,b)\bigr),
\]
and similarly in the reverse direction, with the minimum of the empty set interpreted as $\infty$.
\end{lemma}
\begin{proof}
Consider a directed walk in the union with endpoints in $A$. Every maximal excursion with internal vertices in $B\setminus C$ has endpoints in $C$. These endpoints must be distinct: otherwise the excursion is a nonempty closed walk in the acyclic graph of $B$. Replace an excursion from $c$ to $c'$ by the edge $c\to c'$ in $A$, whose weight equals $d_B(c,c')$ and is at most the excursion weight. By monotonicity, this yields a walk in $A$ of no larger weight. Thus every union path between distinct vertices of $A$ has weight at least their $A$-distance; if this distance is infinite no such path exists. The corresponding statement holds for $B$.

A directed cycle entirely in one side is impossible. If there is a cycle using both $A\setminus C$ and $B\setminus C$, choose a simple directed cycle and start at a vertex of $A\setminus C$. Excursion compression gives a nonempty closed directed walk in $A$ (an edge incident with the starting vertex survives). This is impossible in the acyclic graph of $A$. Therefore the union is acyclic. Direct edges in the two sides and the compression inequality show that the resulting shortest-path metric preserves their distances, including $\infty$.

For a path from $a$ to $b$, choose a vertex $c\in C$ on the path. Compress the part from $a$ to $c$ in $A$ and the part from $c$ to $b$ in $B$. Its weight is at least $d_A(a,c)\oplus d_B(c,b)$. Conversely, when the latter sum is finite, the two direct edges give a path of that weight. This proves the formula. When $C$ is empty there are no cross paths.
\end{proof}

\begin{proposition}\label{prop:fraisse}
The class $\K_{\R}$ is a Fra\"iss\'e class with strong amalgamation, and its countable limit $M_{\R}$ has the following properties:
\begin{enumerate}
\item[(U)] every member of $\K_{\R}$ embeds into $M_{\R}$;
\item[(E)] every embedding $f:A\to M_{\R}$ extends to an embedding of $B$ whenever $A\subseteq B$ belong to $\K_{\R}$.
\end{enumerate}
\end{proposition}
\begin{proof}
The hereditary property is immediate. Lemma~\ref{lem:amalg} applied after renaming proves amalgamation for arbitrary embeddings, with no identifications beyond their common base. The empty-base case gives joint embedding. For every finite cardinality, there are countably many distance matrices over the countable set $R\cup\{\infty\}$, and hence countably many isomorphism types overall. Spaces of arbitrary finite size with all off-diagonal distances infinite exist. Apply the countable-language Fra\"iss\'e theorem (e.g. \cite{Fraisse,TentZiegler}); universality and ultrahomogeneity give (U) and (E).
\end{proof}

A useful feature of the generic space is that an upper bound on distance can be witnessed by a two-edge path. This connects addition of weights with existential quantification and will later allow us to recover some unnamed thresholds from named ones.

\begin{lemma}[Composition of thresholds]\label{lem:composition}
For $r,s>0$, $T_{\R}$ satisfies
\[
 R_{r\oplus s}(x,y)\quad\longleftrightarrow\quad
 \exists z\,(R_r(x,z)\land R_s(z,y)).
\]
Consequently $R_{nr}=(R_r)^n$ for every $n\geq1$, where the right side is $n$-fold relational composition.
\end{lemma}
\begin{proof}
The right-to-left direction is weighted transitivity. For the other, work in $M_{\R}$ with distinct $a,b$ of distance at most $r\oplus s$. Add a new vertex $v$ and edges $a\to v$ of weight $r$ and $v\to b$ of weight $s$, retaining the original edge $a\to b$. The graph is acyclic; the only new route between old vertices has weight $r\oplus s$, so the old distance is unchanged. Shortest-path completion and (E) give the desired point. If $a=b$, both sides are false, by irreflexivity and weighted transitivity. Induction gives the composition identity.
\end{proof}

\subsection{Uniform witnesses to FFSOP and \texorpdfstring{$\mathrm{TP}_2$}{TP2}}\label{sec:tp2}
These properties do not depend on the algebraic growth of $\R$. In particular, they hold both in the NSOP and in the SOP cases of our classification. The $\mathrm{TP}_2$ witness below is related to the witnesses in \cite[Examples 3.13 and 3.15]{Chernikov}; it also yields IP, so no separate IP construction is needed. The point is the uniform validity of these properties at every positive threshold, including idempotent ones.

\begin{proposition}\label{prop:ffsop}
For each $r>0$, $R_r(x,y)$ witnesses FFSOP in $T_{\R}$ and in every reduct containing $R_r$.
\end{proposition}
\begin{proof}
For a finite list $a_0,\ldots,a_{k-1}$ of distinct vertices, assign $d(a_i,a_j)=r$ if $i<j$ and $\infty$ if $i>j$, with zero diagonal. The only triangle inequalities with three distinct vertices and two finite summands reduce to $r\leq r\oplus r$. Thus the space belongs to $\K_{\R}$. By (U) and compactness there is an infinite forward $R_r$-clique. A directed cycle of length $n$ in $R_r$ would yield $R_{nr}(x,x)$ by weighted transitivity, a contradiction, since $nr\in R^+$. This proves FFSOP.

\end{proof}

For $\mathrm{TP}_2$ we use a point lying between two specified vertices. Two choices from the same row will demand a forbidden short path between old vertices, whereas choices from different rows can share the same new point.

\begin{theorem}\label{thm:tp2}
For every $r>0$, the formula
\[
 \psi_r(x;y,z)=R_r(y,x)\land R_r(x,z)
\]
has $\mathrm{TP}_2$, with $2$-inconsistent rows, in $T_{\R}$ and in its reduct to $\{R_r\}$. In particular no nonempty threshold reduct is NTP$_2$ and, since $\mathrm{TP}_2$ implies IP, every such reduct has IP.
\end{theorem}
\begin{proof}
Construct an array of pairwise distinct vertices $a_{ij},b_{ij}$ ($i,j<\omega$), and assign the only finite off-diagonal distances as follows:
\[
 d(a_{ij},b_{k\ell})=2r
 \quad\text{if } i\ne k\text{ or }(i,j)=(k,\ell).
\]
All other off-diagonal distances, in particular $d(a_{ij},b_{i\ell})$ for $j\ne\ell$, are infinite. This is a directed space since there is no directed path of length two in its finite-distance graph. Each finite subspace embeds by (U). We can realize the whole array in $M_{\R}$ by enumerating its vertices and extending embeddings at each step by (E).

For fixed $i$ and distinct $j,\ell$, a simultaneous realization of $\psi_r(x;a_{ij},b_{ij})$ and $\psi_r(x;a_{i\ell},b_{i\ell})$ would imply $R_{2r}(a_{ij},b_{i\ell})$ by weighted transitivity. The specified infinite distance excludes this. This exclusion holds in every elementary extension and gives $2$-inconsistent rows, including after reduct.

Now fix $f:\omega\to\omega$ and a finite set $I$ of row indices. On the old vertices $a_{i,f(i)},b_{i,f(i)}$ for $i\in I$, all forward $a$-to-$b$ distances are $2r$. Add one fresh vertex $v$, with edges of weight $r$ from every selected $a$ to $v$ and from $v$ to every selected $b$. This acyclic graph introduces only new routes between old vertices of weight $2r$, so shortest-path completion preserves their entire subspace. By (E) the extension embeds in $M_{\R}$ fixing the selected vertices. Its new point realizes the selected instances of $\psi_r$. Compactness now gives consistency for the whole selection. The definition of $\mathrm{TP}_2$ is satisfied. The witness uses only the relation $R_r$, so the result holds in the indicated reduct as well.
\end{proof}

\section{Definable cuts and quantifier elimination}\label{sec:general-cuts}
Throughout this section and the next, $\R$ is an arbitrary nontrivial countable distance monoid, and $F\subseteq R^+$ is nonempty. Existence, universality and the finite-extension property of the generic structure were established in Proposition~\ref{prop:fraisse}. The uniform witnesses in Subsection~\ref{sec:tp2} apply without restrictions on initial segments. Our first main step is to identify exactly the cut relations definable in the named threshold language and to eliminate quantifiers after naming them.

A \emph{cut} here is a downward-closed subset of $R^+$ (not necessarily principal); neither $0$ nor $\infty$ belongs to a cut. By closure under $\oplus$ we mean that $a\oplus b\in I$ whenever $a,b\in I$. For $r>0$ put $I_r=\{s\in R^+:s\leq r\}$. For cuts $I,J$ put
\begin{align*}
 I*J&=\{s>0:\exists a\in I\,\exists b\in J\ (s\leq a\oplus b)\},\\
 I\Rightarrow J&=\{s>0:\forall a\in I\ (s\oplus a\in J)\}\qquad(I\ne\varnothing).
\end{align*}
Both are cuts by monotonicity. We only take residuals with nonempty first argument. Given a nonempty set $F\subseteq R^+$, write $L_F=\{R_r:r\in F\}$ and $T_F=T_{\R}\upharpoonright L_F$. Let $\mathcal C_F$ be the family generated from $\varnothing$ and the $I_r$ ($r\in F$) by $*$ and the indicated residuals, allowing finitely many applications of the operations. It is countable. Its cuts are bounded in $R$: if $I\subseteq I_r$ and $J\subseteq I_s$ then $I*J\subseteq I_{r\oplus s}$, while $I\Rightarrow J\subseteq J$ for $I\ne\varnothing$ (since $a\oplus s\geq s$). These observations include the empty cases. On $M_{\R}$ interpret
\[
 P_I(x,y)\quad\Longleftrightarrow\quad x\ne y\text{ and }d(x,y)\in I.
\]
Membership of $\infty$ in a cut is always false. We identify $P_{I_r}$ with $R_r$.

The reason for introducing both cut operations is logical. The sum describes a two-edge path through an existentially quantified vertex. The residual compares the outgoing neighbourhoods of two vertices and can detect a new distance bound by a universal formula. Thus the operations tell us which new distance predicates are already available in a threshold reduct.

\begin{lemma}[Definability of the cut operations]\label{lem:cut-def}
On $M_{\R}$ one has
\begin{align}
 P_{I*J}(x,y)&\longleftrightarrow\exists z\,(P_I(x,z)\land P_J(z,y)),\label{eq:cut-sum}\\
 P_{I\Rightarrow J}(x,y)&\longleftrightarrow x\ne y\land
   \forall z\,(P_I(y,z)\to P_J(x,z))\quad(I\ne\varnothing).\label{eq:cut-res}
\end{align}
Consequently every $P_I$ for $I\in\mathcal C_F$ is parameter-free definable in $L_F$.
\end{lemma}
\begin{proof}
For \eqref{eq:cut-sum}, the triangle inequality proves the right-to-left implication, with directedness excluding a loop. For the converse let $d(a,b)\in I*J$. Choose $u\in I,v\in J$ such that $d(a,b)\leq u\oplus v$. Adjoining a new point on a two-edge path of weights $u,v$ between $a$ and $b$ gives an acyclic graph whose shortest-path completion preserves the original pair, as in Lemma~\ref{lem:composition}. Apply (E). If one cut is empty both sides are false.

For \eqref{eq:cut-res}, the forward implication follows from the triangle inequality and directedness. For distinct $a,b$ not satisfying its left side, choose $u\in I$ with $d(a,b)\oplus u\notin J$. This is also possible if $d(a,b)=\infty$, since $I$ is nonempty. Adjoin a fresh sink $v$ with just the new edge $b\to v$ of weight $u$. Its shortest-path distance from $a$ is $d(a,b)\oplus u$ (possibly $\infty$), and the old pair is unchanged. By (E) this yields a witness to failure of the universal formula. The inequality in \eqref{eq:cut-res} handles the diagonal. The final assertion follows by induction on the finite cut expressions; $P_{\varnothing}$ is the always-false relation.
\end{proof}

Write $T_F^{\mathcal C}$ for the definitional expansion of $T_F$ naming these cuts. In this expansion a cut predicate in an arbitrary model means its defining formula, not membership of an assumed $R$-valued distance. For a finite family $\mathcal A\subseteq\mathcal C_F$ define its finite enlargement
\[
 \mathcal A^+=\mathcal A\cup\{I*J:I,J\in\mathcal A\}
 \cup\{I\Rightarrow J:I,J\in\mathcal A,\ I\ne\varnothing\}.
\]
Agreement on a family of cuts means agreement on coordinate equalities and the truth values of all corresponding $P_I$ on all ordered pairs of coordinates. Every finite family of cuts is linearly ordered by inclusion, since its members are initial subsets of a linear order.

To eliminate one existential quantifier, it is enough to reproduce the pattern of one new point over an old tuple. We do not need to reproduce its exact distances. The enlarged family $\mathcal A^+$ records the two kinds of information needed: sums prevent a new two-edge path from shortening an old distance, and residuals prevent an unwanted cut relation between the new point and the old tuple.

\begin{lemma}[One-point transfer for cuts]\label{lem:cut-transfer}
Suppose two tuples of $M_{\R}$ agree on $\mathcal A^+$. Every one-point extension of the first tuple can be matched by a one-point extension of the second agreeing on $\mathcal A$.
\end{lemma}
\begin{proof}
The key point is that each new edge must be chosen inside its least required cut, but the remaining constraints only require making its weight sufficiently large. Each individual constraint supplies one or two candidate weights; the maximum of the finitely many candidates for an edge satisfies all of them by monotonicity. This works even when the required cut has no greatest member.

If the source witness is an old coordinate, transfer the equality. Otherwise let $A,A'$ be the old spaces with coordinate correspondence $a\mapsto a'$, and let $b\notin A$ be the source witness. Start with the exact weighted graph on $A'$ and add a fresh vertex $v$. For each ordered pair involving $b$ and an element of $A$ on which $P_I$ holds for some $I\in\mathcal A$, introduce a corresponding edge at $v$ with weight to be chosen in the least such cut $I$; call this its required cut. No other new edges are introduced. All the cuts in question are linearly ordered by inclusion. There cannot be two opposite new edges between the same two vertices. For each introduced edge include its original source distance in a list of candidate weights (it belongs to its required cut).

We now add finitely many candidates to these lists. First, for each two-edge passage $a'\to v\to c'$ with required cuts $I,J$, its endpoints are distinct. In the source $d(a,c)\in I*J$ by the triangle inequality. Agreement transfers this relation to $A'$, so choose two weights $i\in I,j\in J$ with $d(a',c')\leq i\oplus j$ and put them on the respective edge lists.

Second, consider a negative relation $\neg P_J(b,c)$ with $J\in\mathcal A$ and a new edge $v\to a'$ with required cut $I$. If $a=c$, the candidate consisting of the original edge weight suffices to prevent violation by that edge alone. If $a\ne c$ and $d(a',c')$ is finite, write $s=d(a',c')>0$. In the source the distance $d(a,c)$ is not in $I\Rightarrow J$: if finite and in that cut, its sum with the original edge weight $d(b,a)\in I$ would belong to $J$, forcing $P_J(b,c)$ by the triangle inequality. If infinite, the cut predicate is false by definition. Agreement on $I\Rightarrow J$ now gives $s\notin I\Rightarrow J$, so choose $i\in I$ with $s\oplus i\notin J$ and put it on the edge list. If the target old distance is infinite there is no old path to constrain. Treat each negative relation $\neg P_J(c,b)$ and each possible last new edge $a'\to v$ in the same way, using the old distance from $c'$ to $a'$ and commutativity. This accounts for every possible first or last new edge.

Give each new edge the maximum of its finite nonempty list of candidates. It remains in its required cut, and monotonicity makes all the lower-bound and nonmembership requirements persist. In particular, every two-edge passage through $v$ between old vertices can be compressed to an old edge of no greater weight. A simple directed cycle through $v$ would compress to a nonempty closed walk in the old graph (a two-edge cycle is excluded by the source orientation). Hence the graph is acyclic. Every path between old vertices compresses to an old walk of no greater weight, and old direct edges are retained. This preserves all old distances exactly, including $\infty$. The completed space is thus an extension of $A'$ in $\K_{\R}$.

The direct edges ensure all positive cut relations at $v$. Conversely a path from $v$ to an old vertex, or from an old vertex to $v$, consists of one new edge and an old segment, since the graph is acyclic. For an empty old segment the original-weight candidate ensures preservation of all negative cut relations. For a nonempty old segment replace its weight by the old distance, which is no greater; the candidates chosen in the second step ensure the resulting sum is outside every cut required to be negative at the endpoint. Its larger original path weight is outside that cut as well. Thus the new distances have exactly the required $\mathcal A$-relations. Apply (E) over $A'$ to realize the completed extension. All constructions take place in actual $R$-spaces, and use no greatest elements of nonprincipal cuts.
\end{proof}

The transfer lemma reduces each existential formula to finitely many possible patterns on its free variables. Iterating it explains why the cut language suffices. To decide whether the original language already suffices, we must check whether its named thresholds account for the sums and residuals.

\begin{theorem}[Quantifier elimination in the cut language]\label{thm:cut-qe}
For every nonempty $F\subseteq R^+$, $T_F^{\mathcal C}$ eliminates quantifiers. Moreover $T_F$ eliminates quantifiers in its original language $L_F$ if and only if both of the following conditions hold:
\begin{enumerate}
\item $r\oplus s\in F$ for all $r,s\in F$;
\item for all $r,s\in F$, the cut $\{u>0:u\oplus r\leq s\}$ is empty or equals $I_t$ for some $t\in F$.
\end{enumerate}
In particular $T_{\R}$ eliminates quantifiers in $L_{\R}$ if and only if every nonempty cut of the form in (2) has a greatest member.
\end{theorem}
\begin{proof}
For a quantifier-free matrix with finite cut support $\mathcal A$, Lemma~\ref{lem:cut-transfer} in both directions determines the truth of an existential quantification from the quantifier-free $\mathcal A^+$-type of the free tuple in $M_{\R}$. There are finitely many such types, so a finite disjunction of their diagrams is a quantifier-free equivalent. Induction eliminates all quantifiers; the equivalences transfer from the generic structure to its complete theory. If (1) and (2) hold, all generated cuts are empty or principal with radius in $F$, since $I_r*I_s=I_{r\oplus s}$ and $I_r\Rightarrow I_s=\{u>0:u\oplus r\leq s\}$. This proves sufficiency.

For necessity, a nonempty cut relation which is quantifier-free definable in $L_F$ must equal $P_{I_t}$ for some $t\in F$. To see this, examine distinct pairs with infinite reverse distance and arbitrary positive forward distance or $\infty$, all available by (U). A quantifier-free formula on these pairs uses only finitely many forward thresholds; it is constant on the intervals between them, and false on the final interval containing $\infty$ if it defines a cut. A nonempty downward-closed set of finite forward distances given by this formula must therefore end at one of the finitely many thresholds, including that threshold. Lemma~\ref{lem:cut-def} now forces (1) and (2). This completes the proof.
\end{proof}

\begin{corollary}[Exactly the definable cuts]\label{cor:definable-cuts}
For any cut $I\subseteq R^+$, the relation $P_I$ on $M_{\R}$ is parameter-free definable in $L_F$ if and only if $I\in\mathcal C_F$ (which includes the empty cut).
\end{corollary}
\begin{proof}
One implication is Lemma~\ref{lem:cut-def}. For the other, use Theorem~\ref{thm:cut-qe} to make a defining formula quantifier-free in the cut expansion. On distinct pairs with reverse distance $\infty$, its truth depends only on membership of the forward distance in finitely many generated cuts. A Boolean combination of a finite chain of cuts that is downward closed and false at $\infty$ is either empty or one of those cuts. Every positive forward distance, and also $\infty$, is realized by (U); hence the defined cut belongs to $\mathcal C_F$. No assumption of principality is needed.
\end{proof}

\section{Classification of the strict order property}\label{sec:general-sop}
We now prove the main classification, in the full language and in every nonempty threshold reduct. Here is the roadmap. Quantifier elimination in the cut expansion reduces a putative strict order and its order axioms to a finite chain of cuts. First, indiscernibility separates common coordinates from disjoint blocks (Lemma~\ref{lem:common}); the resulting finite-cut pattern in a monster model need not have actual $R$-valued distances. The rounding lemma (Lemma~\ref{lem:cut-round}) realizes that pattern as a genuine directed $R$-space, preserving its shift symmetry, and therefore gives exactly isometric single-block profiles over the common base. Finally, Lemma~\ref{lem:active-cuts} uses weights $p_i$ whose doubles escape their own cuts: raising selected cross-block weights and amalgamating two copies eliminates the least cut whose cross-block relations are not already forced through the base. Iteration preserves the putative order by transitivity, but makes its endpoint pair symmetric in all named cuts, a contradiction. No Archimedean or discreteness assumption is used.

\begin{lemma}[Common coordinates]\label{lem:common}
Let $(\bar a_i)_{i<\omega}$ be an indiscernible sequence of finite tuples over a finite parameter tuple $\bar c$ in a relational structure. Let $C$ consist of the entries of $\bar c$ together with the values of all positions constant throughout the sequence, and put $A_i=\rng(\bar a_i)\setminus C$. Then the $A_i$ are pairwise disjoint, all nonconstant positions take values outside $C$, and the coordinate bijections $C\cup A_i\to C\cup A_j$ fixing $C$ preserve all atomic relations on these sets. In particular, for a full threshold language they preserve threshold data; if the distances are actual $R$-values or $\infty$, these maps are isometries.
\end{lemma}
\begin{proof}
Suppose $a_i^p=a_j^q$ with $i<j$. By indiscernibility, $a_u^p=a_v^q$ for all $u<v$. In particular $a_0^p=a_1^q=a_2^q$ and $a_1^p=a_2^q$. From $a_1^q=a_2^q$, indiscernibility of increasing pairs gives $a_u^q=a_v^q$ for all $u<v$, including the first index. Then $a_1^p=a_2^q=a_1^q$; indiscernibility of single tuples gives $a_u^p=a_u^q$ for every $u$. Thus position $p$ is constant as well. A position equal to a parameter at one index equals it at all indices by indiscernibility over $\bar c$. A position meeting a value of a constant position also must be constant: compare it with that constant position at another index and apply the preceding argument (interchanging the two indices if needed). If an element belonged to $A_i\cap A_j$ for $i\ne j$, the two positions representing it would therefore be constant, putting the element in $C$, a contradiction. Equalities among positions are the same in each tuple, so the coordinate maps are well-defined and injective; they are surjective because every point of the target block is a coordinate value. They fix $C$ by definition. Every atomic relation on $C\cup A_i$ can be evaluated on the entries of $\bar a_i$ together with the named parameters: values of constant positions are represented by the same positions in each tuple. Indiscernibility of single tuples over $\bar c$ therefore transfers every such relation, and the conclusion follows. The argument works for an index order of type $\mathbb Z$ as well (use any three increasing indices in the equality argument).
\end{proof}

\subsection{Finite-cell rounding}
We need a realization of the finite cut support of an indiscernible pattern with exactly matching block profiles before restricting to a finite space and applying shortest-path amalgamation. Indiscernibility in the cut language alone does not give actual $R$-valued isometries in a monster model. The following argument resolves this issue without a least positive distance.

We use the following classical form of Dickson's lemma \cite{Dickson}: every subset of $\mathbb N_0^k$ has finitely many coordinatewise minimal elements, and every element of the subset lies above one of them. For completeness, we include its short proof. Every infinite sequence of nonnegative integers admits an infinite nondecreasing subsequence: either some value occurs infinitely often, or one can choose an increasing subsequence. Iterating over the finitely many coordinates gives a nondecreasing pair in every infinite sequence in $\mathbb N_0^k$, excluding an infinite antichain of minimal elements. Descent below any fixed vector terminates since the sum of coordinates decreases. This proves the stated form.

The idea is to replace each finite-distance cell by one carefully chosen weight, rather than to realize every distance type of the indiscernible sequence. A negative relation at the ends of a path must remain negative after the replacement. Dickson's lemma reduces the infinitely many possible path count vectors to finitely many minimal obstructions, so finitely many choices of weights suffice.

\begin{lemma}[Rounding finitely many cut cells]\label{lem:cut-round}
Let $I_1\subsetneq\cdots\subsetneq I_k$ be nonempty cuts, with $k\geq1$ and $I_0=\varnothing$. There exist weights $w_i\in I_i\setminus I_{i-1}$ such that the following holds. Suppose a set $X$ carries a pattern of the cut predicates on distinct vertices (all diagonal predicates are false), every finite restriction of which is realized in an actual directed $R$-space. There is a directed $R$-space on $X$ with exactly those cut predicates. Any permutation preserving the given pattern is an isometry of the constructed space.
\end{lemma}
\begin{proof}
Put $A_i=I_i\setminus I_{i-1}$; each is nonempty. For each $j$ let $U_j\subseteq\mathbb N_0^k$ consist of the count vectors $\nu$ for which some nonempty sum, using $\nu_i$ summands from $A_i$, is outside $I_j$. This excludes the zero vector. Monotonicity and positivity imply that $U_j$ is upward closed in the coordinate order. For every minimal vector of every $U_j$ choose one witnessing list of summands. There are only finitely many such lists by Dickson's lemma. In each cell choose $w_i$ as the maximum of its entries in all the lists, together with one arbitrary member of $A_i$. It still belongs to $A_i$. For any $\nu\in U_j$, choose a minimal vector below it; replacing the witness summands by the corresponding $w_i$ and adding any extra summands cannot decrease the sum. Therefore
\begin{equation}\label{eq:round-out}
 \nu\in U_j\quad\Longrightarrow\quad \bigoplus_{i=1}^k\nu_i w_i\notin I_j.
\end{equation}

On $X$ put an edge from $a$ to $b$ for distinct vertices exactly when $P_{I_k}(a,b)$ holds in the given pattern, with weight $w_i$ for the least cut $I_i$ containing that pair. This graph is acyclic. Indeed, if it contained a finite directed cycle, the finite restriction of the pattern to the vertices of that cycle would be realized in an actual directed $R$-space. For one edge $a\to b$ of the cycle, that realization would give both $d(a,b)<\infty$ and $d(b,a)<\infty$, since the remaining edges form a path from $b$ to $a$. This contradicts directedness, as $a\ne b$. Thus every finite cycle is excluded, and the graph is acyclic.

For distinct vertices $a,b$ with a path between them, consider the set $S_{a,b}\subseteq\mathbb N_0^k$ of count vectors of all finite directed paths from $a$ to $b$. By Dickson's lemma, $S_{a,b}$ has finitely many coordinatewise minimal elements, and every member of $S_{a,b}$ dominates one of them. Each minimal vector is realized by a path. Since the weight map $\nu\mapsto\bigoplus_i\nu_iw_i$ is monotone for the coordinatewise order, the least path weight is attained among these finitely many minimal vectors. Define $d(a,b)$ to be this least weight, put $d(a,b)=\infty$ when there is no path, and put $d(a,a)=0$. Acyclicity ensures that no nonempty path begins and ends at the same vertex, and that two distinct vertices cannot be joined by paths in both directions. Concatenation of paths gives the triangle inequality; positivity follows because every nonempty path has at least one positive edge weight. Thus the construction is a directed $R$-space and does not require a well-order on $R$.

A positive predicate of the original pattern is preserved by its direct edge. If $P_{I_j}(a,b)$ is false, take any path from $a$ to $b$ in the graph. Realize the finite set of its vertices in an actual $R$-space. The distances along its edges belong to the designated cells. Their sum is outside $I_j$, since otherwise the triangle inequality and downward closure would force $P_{I_j}(a,b)$. The finite realization is used only for this particular path; the chosen representatives work simultaneously for all finite paths. Thus the count vector of this path is in $U_j$. Its new weight is outside $I_j$ by \eqref{eq:round-out}. Since any minimum is attained by a path, the new distance is outside $I_j$ as well. The predicates therefore agree exactly with the original pattern. Finally any permutation preserving the pattern preserves all the chosen edge weights, hence all shortest-path distances, including infinity. This proves the last assertion.
\end{proof}

\subsection{Iterated endpoint symmetry}
The next finite construction uses no algebraic growth outside the particular cuts in the formulas. The simpler bounded-radius endpoint estimate for monoids with finite initial segments is recorded later in Lemma~\ref{lem:end}.

We call a cross-block cut relation active when it cannot be recovered from the distances through the common base. These are the relations that may distinguish the two orientations of the endpoint pair. If the least active cut is not closed under $\oplus$, two sufficiently heavy cross-block edges already leave that cut. This permits us to remove it by joining just two consecutive copies, while retaining the individual block profiles.

For disjoint blocks $A,B$ over $C$, a cut $I$ is active for the pair $(A,B)$ if some opposite-block ordered pair $u,v$ satisfies $d(u,v)\in I$ but $\min_{c\in C}(d(u,c)\oplus d(c,v))\notin I$ (the empty minimum is $\infty$). The cut reduct is the relational structure with equality naming the indicated cut predicates.

\begin{lemma}[Eliminating the least active cut]\label{lem:active-cuts}
Let $I_1\subsetneq\cdots\subsetneq I_k$ be nonempty cuts, none closed under $\oplus$. Suppose a finite directed space on $C\cup A\cup B$ has disjoint blocks and a coordinate isometry $C\cup A\cong_C C\cup B$. For an opposite-block ordered pair $u,v$, put
\[
 b_C(u,v)=\min_{c\in C}\bigl(d(u,c)\oplus d(c,v)\bigr)
\]
(with minimum $\infty$ if $C$ is empty). Call $I_j$ active if for some such pair $d(u,v)\in I_j$ but $b_C(u,v)\notin I_j$. If no cut is active, the endpoint swap is an automorphism of the cut reduct on this space. Otherwise, writing $j$ for the least active index, there is a directed space on $C\cup B_0\cup B_1\cup B_2$ with the following properties:
\begin{enumerate}
\item each consecutive piece has the original cut pattern, including equalities and all pairs with $C$;
\item each single-block profile over $C$ is isometric to the original one;
\item no $I_i$ with $i\leq j$ is active on the endpoint pair $B_0,B_2$.
\end{enumerate}
\end{lemma}
\begin{proof}
For each $i$ choose $p_i\in I_i$ with $p_i\oplus p_i\notin I_i$. Such a choice is possible: take a pair witnessing failure of closure and replace both by their maximum. Keep every finite weighted edge inside $C\cup A$ or $C\cup B$. For each ordered pair across $A,B$ proceed as follows. If its distance belongs to no named cut, discard its edge. Otherwise let $i$ be the least index containing its distance. If $b_C(u,v)\in I_i$, discard the direct edge: a path through $C$ already gives that threshold. If not, retain the edge with increased weight $\max\{d(u,v),p_i\}$, which still belongs to $I_i$. This defines a finite weighted subgraph of the original orientation. Every retained edge $x	o y$ has new weight at least its old distance $d(x,y)$. Hence, by repeated use of the old triangle inequality, every sparse path from $u$ to $v$ has weight at least $d(u,v)$. Consequently a negative cut relation cannot become positive in the shortest-path completion: if a new shortest distance belonged to a downward cut $I$, an attaining path would have weight in $I$, and downward closure would force the old distance $d(u,v)$ to belong to $I$ as well.

Conversely, every old positive cross-block relation in $I_i$ has a sparse path witness of weight in $I_i$. If its direct edge is retained, its new weight is $\max\{d(u,v),p_i\}\in I_i$. If that edge is discarded because $b_C(u,v)\in I_i$, a minimizing base point gives a two-edge path through $C$ whose unchanged edge weights sum to $b_C(u,v)\in I_i$. Thus positive relations are preserved, and membership in larger cuts follows by inclusion. For pairs inside either block together with $C$, every finite old distance still has its original direct edge, while every retained edge dominates the old distance between its endpoints. The same path argument gives equality of the completed and old distances. If an old distance is infinite, a sparse path would contradict the old triangle inequality, so it remains infinite. Therefore the completed piece has exactly the original cut pattern and the exact single-block profiles over $C$.

If $j$ is the least active index, every retained cross-block edge has least cut index $i\geq j$. For $i=j$ the new edge has weight at least $p_j$. For $i>j$ its original distance is outside $I_j$ and thus greater than $p_j$. Consequently every retained cross-block edge has weight at least $p_j$.

Take two copies of the modified piece and identify the right block of the first with the left block of the second over $C$ by the given coordinate isometry. Lemma~\ref{lem:amalg} yields a shortest-path amalgam. Its distances can be computed in the union of the two sparse graphs just constructed: each finite edge of a completed piece is realized by a path of exactly its weight in its own sparse graph, so replacing such edges preserves path weights. The union of the sparse graphs is acyclic. Indeed, each sparse edge is a finite pair in the shortest-path completion of its own piece. A directed cycle in the sparse union would therefore give a directed cycle in the union of the two completed distance graphs. The latter is impossible by the excursion-compression argument in Lemma~\ref{lem:amalg}, since the completed pieces agree exactly on their common subspace $C\cup B_1$.

We now distinguish paths according to whether they meet $C$. Consider a path from $u\in B_0$ to $v\in B_2$. If it avoids $C$, delete $C$ and label the remaining vertices by their block indices $0,1,2$. Every edge of the union lies in one of the two sparse pieces, so its endpoint labels are equal or consecutive; in particular there is no edge joining blocks $0$ and $2$. The path must therefore contain a retained cross-block edge from $B_0$ to $B_1$ and a distinct retained cross-block edge from $B_1$ to $B_2$. The same argument, with the orientation reversed, applies to a path from $B_2$ to $B_0$. Each of these two edges has weight at least $p_j$, and all other edge weights are nonnegative. Hence every path avoiding $C$ between opposite endpoint blocks has weight at least $p_j\oplus p_j$, which lies outside $I_j$ and therefore outside every $I_i$ with $i\leq j$.

On the other hand, if a path from $u$ to $v$ meets $C$, choose a vertex $c\in C$ on it and split the path at $c$. Repeated application of the triangle inequality gives
\[
 d(u,c)\oplus d(c,v)\leq \operatorname{wt}(\gamma),
\]
so $b_C(u,v)\leq\operatorname{wt}(\gamma)$. Consequently, if the path weight belongs to a downward cut $I_i$, then $b_C(u,v)\in I_i$. Combining the two cases, any path whose weight belongs to $I_i$ for $i\leq j$ must meet $C$, and its endpoint pair then satisfies $b_C(u,v)\in I_i$. In particular, if the endpoint distance belongs to $I_i$, an attaining shortest path has weight in $I_i$ and must meet $C$; splitting it at a vertex of $C$ proves that $b_C(u,v)\in I_i$. This proves (3); (1) and (2) follow from preservation of each modified piece.

Finally, for any pair in opposite blocks, the triangle inequality gives $d(u,v)\leq b_C(u,v)$. In the absence of active cuts, membership in each cut is therefore equivalent to membership of $b_C(u,v)$ in it. The isometry of the single-block profiles makes this expression invariant under the coordinatewise endpoint swap (in both orientations). Relations inside blocks and with $C$ are also preserved, and equality is preserved by the bijection. This proves the first assertion.
\end{proof}

We can now relate definable strict orders to the algebra of the generated cuts. A nonempty additive cut itself supplies a transitive relation with arbitrarily long chains. Conversely, if no such cut is generated, any putative order uses only finitely many cuts; the rounding and amalgamation lemmas allow us to make its endpoints indistinguishable when exchanged. This contradicts the asymmetry of a strict order.

\begin{theorem}[General strict-order classification]\label{thm:general-sop}
Let $\R$ be a nontrivial countable distance monoid and let $\varnothing\ne F\subseteq R^+$. The following are equivalent:
\begin{enumerate}
\item $T_F$ is NSOP;
\item no nonempty member of $\mathcal C_F$ is closed under $\oplus$.
\end{enumerate}
In particular this classifies SOP in the full threshold language (take $F=R^+$) and in every threshold reduct.
\end{theorem}
\begin{proof}
We already have FFSOP in every indicated reduct. If a nonempty cut $I\in\mathcal C_F$ is closed under $\oplus$, $P_I$ is irreflexive and transitive on $M_{\R}$ by the triangle inequality and directedness. It contains $R_r$ for some $r\in I$ and therefore has arbitrarily long chains by (U), hence an infinite chain in an elementary extension. By Lemma~\ref{lem:cut-def} this is a definable strict order in the original reduct. Thus NSOP implies (2).

Conversely assume (2) and suppose a formula $\rho(\bar x,\bar y;\bar z)$ defines a strict order with an infinite chain at some parameter tuple $\bar c$ in a sufficiently saturated model of $T_F$. Include any domain restriction in $\rho$. By definitional expansion and Theorem~\ref{thm:cut-qe}, choose quantifier-free cut formulas $\theta(\bar x,\bar y;\bar z)$ and $\chi(\bar z)$ equivalent respectively to $\rho$ and to the assertion that $\rho(-,-;\bar z)$ is irreflexive and transitive. Choose a finite family of nonempty cuts $I_1\subsetneq\cdots\subsetneq I_k$ containing their supports, after replacing empty cut predicates by falsity. If necessary include one of the original principal cuts to make the family nonempty. By assumption none is closed under $\oplus$.

By Ramsey's theorem and compactness choose a $\bar c$-indiscernible chain $(\bar a_i)_{i\in\mathbb Z}$ in the cut expansion with $\theta(\bar a_i,\bar a_j;\bar c)$ for all $i<j$, and with $\chi(\bar c)$. The equality argument of Lemma~\ref{lem:common} applies to this sequence: the constant positions and the parameters form a finite set $C$, the other entries form pairwise disjoint blocks $A_i$, and the coordinate bijections preserve the named cut patterns. The nonconstant block is nonempty by irreflexivity. We use only this equality and relational conclusion here, not an assertion that all monster-model distances lie in $R$. On $X=C\cup\bigcup_{i\in\mathbb Z}A_i$ consider the finite-family cut pattern. Each finite restriction is realized in $M_{\R}$: its complete finite relational diagram is a finite conjunction of cut predicates, their negations, equalities and inequalities, and its existential closure is true in the complete expanded theory. The shift on the blocks, by corresponding coordinates and fixing $C$, preserves this pattern by indiscernibility (constant coordinates can be included in any tuple used to express the pattern).

Apply Lemma~\ref{lem:cut-round} to $X$. In the resulting actual $R$-space the shift is an isometry, so the two blocks $A_0,A_1$ have identical exact profiles over $C$. The cut pattern, and hence $\theta$ on their corresponding tuples and $\chi$ on the named parameters, is unchanged. Restrict to this finite space. In what follows interpret truth of the quantifier-free formulas on finite spaces through their cut patterns: by (U), embedding a finite space into $M_{\R}$ preserves all these patterns. In particular whenever $\chi$ holds, in the generic structure the relation $\theta$ is irreflexive and transitive, regardless of the particular image of the parameters.

If there is an active cut for our finite pair of blocks, apply Lemma~\ref{lem:active-cuts}. Embed the resulting three-block space into $M_{\R}$ by (U). Its two consecutive pairs satisfy $\theta$ with the same parameters and $\chi$ still holds. Transitivity gives $\theta$ on the ordered endpoint pair. Restrict to the two outer blocks together with $C$; they have exactly the same single-block profiles as before and now every cut up to and including the previously least active index is inactive. If a cut remains active, repeat this operation on the new endpoint pair, always retaining the ordered $\theta$-relation. Each step strictly increases the least active index, or eliminates all active cuts. After at most $k$ steps none remain: property (3) eliminates all indices at most the current least active index on the new pair, and property (2) keeps the exact profiles required for the next application. This argument retains the base coordinates and the repeated coordinates at every step.

For the final finite pair, the last assertion of Lemma~\ref{lem:active-cuts} gives the coordinatewise swap fixing $C$ as an automorphism of the cut reduct on the endpoint space. It preserves $\theta$, so $\theta$ holds in both directions between the corresponding tuples. Embed this space in $M_{\R}$, where $\chi$ makes $\theta$ a strict order. Transitivity then implies a diagonal instance, contradicting irreflexivity. This proves NSOP and finishes the classification.
\end{proof}

\begin{corollary}[Consequences for the original language]\label{cor:cut-consequences}
For an arbitrary nontrivial countable distance monoid $\R$:
\begin{enumerate}
\item If $T_{\R}$ eliminates quantifiers, it is NSOP if and only if $R$ has no positive idempotent. More generally, if $T_F$ eliminates quantifiers, it is NSOP if and only if $F$ contains no idempotent.
\item If for all $a,b>0$ some $n\geq1$ satisfies $na>b$, then $T_{\R}$ and all its nonempty threshold reducts are NSOP (with no assumption of quantifier elimination).
\item If $G$ is any nonzero countable linearly ordered abelian group, not necessarily Archimedean, and $R=G_{\geq0}$, then $T_R$ eliminates quantifiers and is NSOP, with FFSOP, IP and $\mathrm{TP}_2$ at every positive threshold.
\end{enumerate}
\end{corollary}
\begin{proof}
Under quantifier elimination Theorem~\ref{thm:cut-qe} makes every nonempty generated cut principal with radius in $F$. A principal cut $I_r$ is closed under $\oplus$ precisely when $r\oplus r=r$, by monotonicity and the least-element property of $0$. Apply Theorem~\ref{thm:general-sop}. For (2), each generated cut is bounded above by some element of $R$ (by the bounds at the start of Section~\ref{sec:general-cuts}), while a nonempty cut closed under addition contains every positive multiple of any of its elements, contradicting the stated growth property. For (3), for positive $r,s\in G$ the residual $\{u>0:u+r\leq s\}$ is empty if $s\leq r$ and is $I_{s-r}$ otherwise. Theorem~\ref{thm:cut-qe} gives quantifier elimination. Cancellation in the group rules out a positive idempotent; apply (1) and the uniform witnesses in Subsection~\ref{sec:tp2}.
\end{proof}

\subsection{The lexicographic monoid and decision procedures}
This subsection first gives a motivating example in dimension two, and then classifies the SOP/NSOP dichotomy for every nonempty threshold reduct of the full generic theory of a finite-dimensional lexicographic orthant with coordinatewise addition. The criterion is rational rank one. No finer distinction among theories on either side of this dichotomy is asserted.

\begin{example}[A lexicographic counterexample]\label{ex:lex}
Let $R=\N_0^2$ with componentwise addition and the lexicographic order (first coordinate first), and put $e=(0,1)$ and $t=(1,0)$. The generic theory has SOP and fails quantifier elimination, although $R$ has no positive idempotent; SOP already occurs in the reduct to $\{R_e,R_t\}$.

Indeed, the generated cut
\[
 K_1=I_e\Rightarrow I_t=\{(0,n):n\geq1\}
\]
is nonempty and additive. Theorem~\ref{thm:general-sop} therefore gives SOP. More explicitly, the formula
\[
 \lambda(x,y):=x\ne y\ \land\ \forall z\bigl(R_e(y,z)\to R_t(x,z)\bigr)
\]
defines $x\ne y$ and $d(x,y)<t$ in the generic structure. If $d(x,y)<t$, then $d(x,y)=(0,n)$ and $d(x,y)\oplus e=(0,n+1)<t$, so the implication follows by the triangle inequality. If $d(x,y)\geq t$ (including $\infty$), adjoining a fresh point $z$ with the sole new edge $y\to z$ of weight $e$ gives $d(x,z)>t$; the extension property therefore witnesses failure of the implication. Since the positive distances below $t$ are closed under addition, $\lambda$ is an irreflexive transitive relation. It has arbitrarily long finite chains because $R_e$ does, and hence witnesses SOP.

The same cut $K_1$ is nonprincipal, so the original-language quantifier-elimination criterion in Theorem~\ref{thm:cut-qe} also shows that the full theory does not eliminate quantifiers. Directly, no finite threshold language defines $\lambda$: for any finite threshold set, choose $n$ larger than every second coordinate of its thresholds below $t$. Pairs of forward distances $(0,n)$ and $t$, with reverse distance $\infty$, then agree on that finite language but are distinguished by $\lambda$.
\end{example}

The example is the two-dimensional instance of Proposition~\ref{prop:lex-decision}; its purpose is to exhibit the nonprincipal additive cut that motivates the general rational-rank criterion.

\begin{lemma}[Lexicographic prefix cuts]\label{lem:lex-prefix}
Let $1\leq m<k$ and let $c=(c_1,\ldots,c_m)\in\N_0^m$ with $c_m>0$. Define
\[
 J_c=\{u\in\N_0^k\setminus\{0\}:(u_1,\ldots,u_m)<_{\rm lex}c\},
 \qquad
 H_m=\{u\in\N_0^k\setminus\{0\}:u_1=\cdots=u_m=0\}.
\]
Then $J_c$ is a downward cut and
\[
                         J_c\Rightarrow J_c=H_m.
\]
In particular, $H_m$ is a nonempty additive cut.
\end{lemma}
\begin{proof}
Downward closure of $J_c$ follows by comparing the first $m$ coordinates. If $u\in H_m$ and $v\in J_c$, then $u+v$ has the same first $m$ coordinates as $v$, so $u+v\in J_c$. Thus $H_m\subseteq J_c\Rightarrow J_c$.

Conversely, let $u\notin H_m$. Its prefix $\alpha=(u_1,\ldots,u_m)$ is nonzero. If $c-e_m\ne0$, where $e_m$ is the last standard basis vector of $\N_0^m$, choose
\[
 v=(c_1,\ldots,c_{m-1},c_m-1,0,\ldots,0).
\]
Then $v\in J_c$, while the nonzero nonnegative prefix $\alpha$ gives
$c-e_m+\alpha\geq_{\rm lex}c$; hence $u+v\notin J_c$. If $c-e_m=0$, then $c=e_m$. Since $m<k$, take $v=e_{m+1}$. Again $v\in J_c$, and the nonzero prefix $\alpha$ satisfies $\alpha\geq_{\rm lex}e_m$, so $u+v\notin J_c$. Therefore $u\notin J_c\Rightarrow J_c$, proving the equality. Finally, $H_m$ is nonempty because $e_{m+1}\in H_m$, and it is closed under coordinatewise addition.
\end{proof}

\begin{proposition}[Lexicographic orthants and rational rank]\label{prop:lex-decision}
Let $k\geq2$, let $R=\N_0^k$ with coordinatewise addition and the lexicographic order, and let $F\subseteq R^+$ be nonempty. Then
\[
 T_F\text{ is NSOP}\quad\Longleftrightarrow\quad
 \dim_{\mathbb Q}\operatorname{span}_{\mathbb Q}(F)=1.
\]
For finite $F$, this is decidable by testing whether all $2\times2$ minors of the matrix whose rows are the vectors in $F$ vanish.
\end{proposition}
\begin{proof}
Suppose first that the rational span of $F$ has dimension one. Let $g\in\N_0^k$ be the primitive integer vector on this ray. Every member of $F$ is then a positive integer multiple of $g$. For positive integers $m,n$,
\[
 I_{mg}*I_{ng}=I_{(m+n)g},\qquad
 I_{mg}\Rightarrow I_{ng}=\begin{cases}I_{(n-m)g},&n>m,\\\varnothing,&n\leq m.\end{cases}
\]
Thus every nonempty cut generated from $F$ is principal with radius on this ray. No such cut is closed under addition, since $2mg>mg$. Theorem~\ref{thm:general-sop} gives NSOP.

Conversely, suppose that $F$ contains two linearly independent vectors $r,s$. Let $i$ be the first coordinate at which at least one of them is nonzero. Choose $t_0\in F$ with $(t_0)_i>0$, and let $q$ be the other vector. Both have zero coordinates before $i$.

If $q_i=0$, set $v=q$. Its first nonzero coordinate $j$ is greater than $i$, and $I_v\in\mathcal C_F$. Suppose instead that $q_i>0$. Take the positive integer multiples $q_i t_0$ and $(t_0)_i q$, which have equal $i$th coordinates. They are distinct by linear independence. Let $w$ be the larger and $z$ the smaller in lexicographic order, and put $d=w-z\in\mathbb Z^k$. Its first nonzero coordinate is some $j>i$, with $d_j>0$. The principal cuts $I_z,I_w$ are in $\mathcal C_F$, since they are obtained from the original threshold cuts by iterated $*$, so
\[
                         J:=I_z\Rightarrow I_w
                           =\{u\in R^+:u\leq_{\rm lex}d\}
\]
belongs to $\mathcal C_F$. If $d\in R^+$, take $v=d$; then $I_v=J\in\mathcal C_F$ and its first nonzero coordinate is $j>i$. If $d\notin R$, let $q_0$ be the first coordinate after $j$ with $d_{q_0}<0$, and let $m<q_0$ be the last coordinate with $d_m>0$. Such an $m$ exists because $d_j>0$. All coordinates strictly between $m$ and $q_0$ are zero, and $c=(d_1,\ldots,d_m)\in\N_0^m$ with $c_m>0$. If the first $m$ coordinates of $u\in R^+$ are less than $c$ in lexicographic order, then $u<_{\rm lex}d$; if they are greater, then $u>_{\rm lex}d$. If they equal $c$, the nonnegative tail of $u$ is lexicographically greater than the tail of $d$, which begins with zeros followed by the negative entry $d_{q_0}$. Thus $u\not\leq_{\rm lex}d$ in the equality case. Consequently $J=J_c$; by Lemma~\ref{lem:lex-prefix}, the cut $J\Rightarrow J=H_m$ is a nonempty additive member of $\mathcal C_F$. Theorem~\ref{thm:general-sop} gives SOP.

It remains to treat the cases in which we have obtained $v\in R^+$ with $I_v\in\mathcal C_F$ and first nonzero coordinate $j>i$ (namely $q_i=0$ or $d\in R^+$). Let $m<j$ be the last coordinate with $(t_0)_m>0$; it exists since $(t_0)_i>0$. Choose $n$ such that $n v_j>(t_0)_j$. Since $t_0\in F$, the cut $I_{t_0}$ is a generator. The cut $I_{nv}$ is the $n$-fold cut sum of $I_v$ (by coordinatewise addition and monotonicity); it too belongs to $\mathcal C_F$. The definition of the residual gives
\[
 I_{nv}\Rightarrow I_{t_0}=J_c,
 \qquad c=((t_0)_1,\ldots,(t_0)_m).
\]
To verify the equality, note that $nv$ vanishes in coordinates before $j$. If the first $m$ coordinates of $u$ are less than $c$, then $u+nv<_{\rm lex}t_0$; if greater, then $u+nv>_{\rm lex}t_0$. If they agree with $c$, the next coordinates of $t_0$ up to but not including $j$ are all zero. Nonnegativity of $u$ either forces a strict excess there or, if equality persists, the choice $nv_j>(t_0)_j$ forces strict excess at $j$. This proves the displayed residual equality. By Lemma~\ref{lem:lex-prefix}, $J_c\Rightarrow J_c=H_m$. The lemma also gives that $H_m$ is nonempty and closed under addition. Again Theorem~\ref{thm:general-sop} gives SOP.

We have proved that every pair of linearly independent thresholds generates a nonempty additive cut, while rational rank one yields only nonadditive principal cuts. This proves the equivalence. The matrix test is the usual rank-one criterion over $\mathbb Q$.
\end{proof}

\begin{table}[htbp]
\caption{Generated cuts and the strict order in representative reducts.}\label{tab:cut-examples}
\small\centering
\begin{tabular}{@{}p{.21\linewidth}p{.25\linewidth}>{\raggedright\arraybackslash}p{.34\linewidth}p{.12\linewidth}@{}}
\hline
Monoid & $F$ & Generated cuts or obstruction & Outcome\\ \hline
$(\N_0,+)$ & $\{1\}$ & $I_n$ ($n\geq1$); none additive & NSOP\\[3pt]
$(\N_0,\max)$ & $\{1\}$ & $I_1$; additive & SOP\\[3pt]
$\mathbb Q_{\geq0}$ & $\{1\}$ & $I_n$ ($n\geq1$); none additive & NSOP\\[3pt]
$\N_0^2$ (lex) & $\{e\}$ & $I_{ne}$ ($n\geq1$); none additive & NSOP\\[3pt]
$\N_0^2$ (lex) & $\{e,t\}$ & includes the nonprincipal additive cut $K_1$ & SOP\\[3pt]
$\N_0^3$ (lex) & $\{(0,1,0),$\newline $(0,0,1)\}$ & includes $H_2$ (positive third-coordinate axis) & SOP\\[3pt]
$(\mathbb Z^2_{\mathrm{lex}})_{\geq0}$ & $\{e,t\}$ & positive principal cuts only; none additive & NSOP\\ \hline
\end{tabular}
\end{table}

Table~\ref{tab:cut-examples} summarizes the examples (only nonempty generated cuts are listed), with $e=(0,1)$ and $t=(1,0)$ in the two-dimensional rows. In the three-dimensional row, $I_{(0,0,1)}\Rightarrow I_{(0,1,0)}=H_2$: adding $(0,0,1)$ stays at or below $(0,1,0)$ precisely for positive vectors whose first two coordinates vanish.

\paragraph{The endpoint-symmetry obstruction.}
In the two-dimensional reduct with $F=\{e,t\}$, the additive cut $K_1=I_e\Rightarrow I_t$ is an explicit obstruction to the conclusion of Lemma~\ref{lem:active-cuts} when its nonadditivity hypothesis is dropped. For singleton blocks over an empty base with forward distance $e$, the cut $K_1$ is active. Any finite chain of such forward edges still has its forward endpoint distance in $K_1$ by the triangle inequality, while the reverse distance is infinite by directedness. Hence no finite chaining of this pattern makes the endpoints symmetric in $P_{K_1}$. In contrast, no cut generated by the single threshold $e$ is additive.

The rational-rank criterion uses coordinatewise addition and the translation-invariant lexicographic order on $\mathbb Z^k$, notably in the difference $w-z$ in its proof. It is not a classification for arbitrary monoid operations on the same ordered set. For example, with lexicographic maximum as the monoid operation, every positive threshold is idempotent, so even each single-threshold reduct has SOP by Theorem~\ref{thm:general-sop}. For finite monoids given by operation and order tables, the criterion is also decidable for any specified nonempty $F$: enumerate the finite set of cuts, close the initial family under the two operations until no new cut appears, and test each nonempty generated cut for closure under addition. For any ordered abelian group cone the answer is always NSOP, even for arbitrary nonempty $F$, by Corollary~\ref{cor:cut-consequences}(3) and preservation under reducts.

\section{Quantitative elimination, axiomatization and reducts}\label{sec:qe}
\subsection{Finite-radius extension and quantitative elimination}
Until Subsection~\ref{sec:reduct}, assume that $\R$ has finite initial segments, and write $e=\min R^+$. The finite-radius extension argument and the sharp quantifier-rank bound generalize the integer-valued results of \cite[Lemma 3.1, Corollary 3.2 and Proposition 3.3]{KhanakiAdler} to general monoids with finite initial segments.
For $r>0$, let $L_{\leq r}:=\{R_s:0<s\leq r\}$ and $L_{<r}:=\{R_s:0<s<r\}$, with equality always available. These are finite languages. Equality of quantifier-free types in $L_{\leq r}$ means agreement on equalities, on every exact directed distance at most $r$, and on whether a distance exceeds $r$ (including infinity). In particular the truncated data are finite, even if $L_{\R}$ is infinite.

Here the aim is not just to eliminate quantifiers, but to bound how far the resulting formula needs to look. A path through the newly adjoined point has two new edges, each of weight at most $r$. The doubled input radius is enough to control such passages.

\begin{lemma}[Finite-radius extension]\label{lem:radius}
Let $r>0$, and let $\bar a,\bar a'$ be tuples of $M_{\R}$ with the same quantifier-free $L_{\leq 2r}$-type. For every $b\in M_{\R}$ there is $b'\in M_{\R}$ such that $(\bar a,b)$ and $(\bar a',b')$ have the same quantifier-free $L_{\leq r}$-type.
\end{lemma}
\begin{proof}
If $b$ is a coordinate of $\bar a$, choose the corresponding coordinate of $\bar a'$. Otherwise put $A=\rng(\bar a)$ and $A'=\rng(\bar a')$, and denote the coordinate bijection by $u\mapsto u'$. Start with the full weighted graph on $A'$ and add a fresh vertex $v$. Add an edge $u'\to v$ of weight $d(u,b)$ when $d(u,b)\leq r$, and an edge $v\to u'$ of weight $d(b,u)$ when $d(b,u)\leq r$. No other new edges are added.

Every passage $u'\to v\to w'$ has weight $t=d(u,b)\oplus d(b,w)\leq 2r$. Its endpoints are distinct, since opposite finite distances between $u$ and $b$ are impossible. In the original space $d(u,w)\leq t$; agreement on $L_{\leq 2r}$ therefore yields $d(u',w')\leq t$. We can replace the passage by an old edge of no larger weight. A simple directed cycle through $v$ would compress to a nonempty directed closed walk in $A'$ (and a two-edge cycle is already excluded). The graph is consequently acyclic, and compression also proves that no path between old vertices can decrease their original distance or introduce an old finite distance where none existed. Thus shortest-path completion gives a directed $\R$-space extending $A'$.

It remains to check the truncated relations involving $v$. Each positive relation of radius at most $r$ that held for $b$ holds for $v$ by the new direct edge. Conversely, if a path between $v$ and $u'$ in either direction has weight at most $s\leq r$, every edge in it has weight at most $r$. The new edge adjacent to $v$ corresponds to an edge adjacent to $b$ of the same weight; each old edge has the same exact weight in $A$ by agreement on $L_{\leq 2r}$. Translating the path to $A\cup\{b\}$ and using the triangle inequality gives the corresponding relation at radius $s$. This checks negative as well as positive relations, without requiring strictly increasing addition. Finally embed the completed space into $M_{\R}$ over $A'$ by (E); the image of $v$ is $b'$.
\end{proof}

\begin{corollary}[One-step quantitative elimination]\label{cor:qe}
Assume finite initial segments. If $\theta(\bar x,y)$ is quantifier-free in $L_{\leq r}$, then $\exists y\,\theta(\bar x,y)$ is equivalent modulo $T_{\R}$ to a quantifier-free formula in $L_{\leq 2r}$. The qualitative quantifier-elimination assertion is already contained in Theorem~\ref{thm:cut-qe}; the content here is the explicit radius bound.
\end{corollary}
\begin{proof}
Lemma~\ref{lem:radius}, applied in both directions, shows that truth of the existential formula in $M_{\R}$ depends only on the quantifier-free $L_{\leq 2r}$-type of its free tuple. There are finitely many atomic formulas on a fixed finite list of variables in this finite relational language, so only finitely many such types. The disjunction of the types for which the existential formula is true is the required quantifier-free formula (using truth and falsity as empty Boolean combinations). The universal closure of the equivalence holds in $M_{\R}$, hence in its complete theory.
\end{proof}

The previous corollary doubles the radius for one quantifier. Repeated doubling suggests the bound below. To test its sharpness we use formulas that ask for successively longer paths, with the length doubled at each quantifier nesting step.

\begin{theorem}[Optimal quantifier-rank bound]\label{thm:bound}
Let $r>0$ and $q\geq0$. Each $L_{\leq r}$-formula of quantifier rank at most $q$ is equivalent modulo $T_{\R}$ to a quantifier-free formula in $L_{\leq 2^qr}$. For each $r,q$ there exists a formula of quantifier rank exactly $q$ in the single relation $R_r$ with no quantifier-free equivalent in $L_{<2^qr}$.
\end{theorem}
\begin{proof}
The upper bound follows by induction on formulas. Boolean combinations take the maximum of the bounds for their constituents. Each single quantifier doubles the radius by Corollary~\ref{cor:qe}; a universal quantifier is handled by negation. The quantifier-rank convention counts nesting depth, not the total number of quantifiers.

For sharpness define $\phi_0(x,y)=R_r(x,y)$ and, using fresh bound variables in each occurrence,
\[
 \phi_{j+1}(x,y)=\exists z\,(\phi_j(x,z)\land\phi_j(z,y)).
\]
By Lemma~\ref{lem:composition}, $\phi_q$ is equivalent to $R_{2^qr}$ and has rank exactly $q$. Put $t=2^qr$. By (U) there are pairs with forward distance $t$ and with forward distance $\infty$, respectively, and infinite backward distances in both cases. Their quantifier-free $L_{<t}$-types agree, but $R_t$ distinguishes them. This works also when $t$ is the greatest finite distance; $L_{<t}$ is the equality language if $t=e$. This proves the asserted optimality. In particular, taking $q=1$ gives the sharp input radius of Lemma~\ref{lem:radius}: one of these pairs admits an intermediary with both edges of radius $r$, whereas the other does not.
\end{proof}

\subsection{The idempotent criterion and examples}
Continuing under the finite-initial-segments hypothesis, we recover the original classification by positive idempotents from the general theorem. The elementary growth equivalence is also needed for finite truncations.

\begin{lemma}\label{lem:algebra}
The following are equivalent:
\begin{enumerate}
\item $R$ has no positive idempotent;
\item for every $r\in R$ some $m\geq1$ satisfies $me>r$;
\item $\R$ is infinite and Archimedean.
\end{enumerate}
\end{lemma}
\begin{proof}
If a positive idempotent $t$ exists, then $e\leq t$ implies $me\leq mt=t$ for all $m\geq1$. Conversely, if $(me)_{m\geq1}$ is bounded by $r$, it is a nondecreasing sequence in the finite set $[0,r]$ and is eventually constant, say equal to $t=ke$ for every $m\geq k$. Then $t\oplus t=(2k)e=t>0$. This proves the first equivalence. If the second condition holds then $R$ is infinite and, for any $a,b>0$, choose $m$ with $me>b$ and use $ma\geq me$. Conversely, if $R$ is infinite with finite initial segments it has no greatest element. Given $r$, choose $s>r$ and use the Archimedean property to find $m$ with $s\leq me$.
\end{proof}

\begin{remark}
The word Archimedean in Lemma~\ref{lem:algebra} is used in the non-strict sense $b\leq na$ of \cite[Definition 6.2]{ConantNeo}. Infinitude is essential in the third condition: a nontrivial finite truncated additive monoid can be Archimedean and still have a positive idempotent. The strict growth condition in the second item avoids this ambiguity.
\end{remark}

\begin{proof}[Proof of Theorem~\ref{thm:main}(3)]
By Lemma~\ref{lem:algebra}, the last three conditions are equivalent. Quantifier elimination for the full threshold theory follows from Theorem~\ref{thm:cut-qe}, since every nonempty bounded residual has a greatest element, or directly from Corollary~\ref{cor:qe}. Corollary~\ref{cor:cut-consequences}(1) therefore identifies NSOP with absence of a positive idempotent. Every reduct of an NSOP theory is NSOP: a definable strict order with arbitrarily long chains in the reduct would give, by compactness, such an order in an elementary extension of the expansion. Conversely, if a positive idempotent exists, the proof of Lemma~\ref{lem:algebra} shows that the bounded sequence of multiples of $e$ stabilizes at a positive idempotent $ke$. By Lemma~\ref{lem:composition}, $R_{ke}=(R_e)^k$ is definable in the least-threshold reduct. It is irreflexive and transitive, and has arbitrarily long chains by Proposition~\ref{prop:ffsop}. Thus the least-threshold reduct has SOP, completing the equivalences.
\end{proof}

\begin{corollary}\label{cor:examples}
Every finite nontrivial distance monoid gives a generic theory with SOP. Every nontrivial additive submonoid of $(\N_0,+)$ with its natural order gives a generic theory with NSOP, FFSOP, and $\mathrm{TP}_2$. For $(\N_0,\max)$ the generic theory has SOP. In particular the generic theory over $(\N_0,+)$ is Adler's NSOP example.
\end{corollary}
\begin{proof}
The greatest element of a finite monoid is idempotent, by monotonicity and maximality. An additive submonoid of the nonnegative integers has no positive idempotent, while every positive element is idempotent for the maximum operation. Apply Theorem~\ref{thm:main}(3), Proposition~\ref{prop:ffsop} and Theorem~\ref{thm:tp2}. For the last identification, the axioms \eqref{eq:univ} for ordinary addition are precisely those in Adler's slide 15 \cite[slide 15]{Adler} (with monotonicity written for all comparable radii rather than just successors).
\end{proof}

\paragraph{Examples beyond integer additive submonoids.}
The infinite monoid $R=\{m+n\sqrt{2}:m,n\in\N_0\}$ with ordinary addition and order has finite initial segments: $m+n\sqrt{2}\leq t$ bounds both $m$ and $n$. It has no positive idempotent. It cannot embed as a monoid into $(\N_0,+)$: images $a,b>0$ of $1,\sqrt2$ would imply equality of the images of $b\cdot1$ and $a\cdot\sqrt2$, although those elements are distinct. Hence the NSOP side is not confined to numerical additive submonoids.

For a noncancellative example, take $R=\N_0$ with its natural order and identity $0$, and for positive $i,j$ set
\[
 i\oplus j=2\lceil i/2\rceil+2\lceil j/2\rceil.
\]
For positive arguments the rounding map $f(i)=2\lceil i/2\rceil$ is monotone and satisfies $f(f(i)+f(j))=f(i)+f(j)$; this verifies associativity, and the remaining monoid axioms follow directly, including monotonicity at zero. Every positive sum $i\oplus i$ is strictly greater than $i$. But $1\oplus1=1\oplus2=4$, so cancellation fails, and there is no embedding into any additive submonoid of $\mathbb R$. Both examples have NSOP, FFSOP and $\mathrm{TP}_2$ by Theorem~\ref{thm:main}(3) and Subsection~\ref{sec:tp2}.

\subsection{A direct bounded-radius endpoint construction}
For applications to general graphs, it is useful to retain the elementary geometric endpoint lemma underlying the integer-valued exposition in \cite[Section 5]{KhanakiAdler}. It gives an explicit optimal chain-length bound in the discrete setting, rather than the iterative cut construction in Section~\ref{sec:general-sop}. The general classification already implies NSOP in the present case, so we do not repeat its proof here. The lemma itself requires only a least positive weight $e$ and the indicated inequality.

\begin{lemma}[Endpoint symmetry]\label{lem:end}
Let $C,A_0,A_1$ be pairwise disjoint finite sets carrying a directed $\R$-space on their union, and suppose there is an isometry $\iota:C\cup A_0\to C\cup A_1$ fixing $C$ pointwise. Fix $r>0$ and $m\geq1$ with $me>r$. There is a directed space $D$ on $C\cup B_0\cup\cdots\cup B_m$ with pairwise disjoint copies $B_i$ of the enumerated noncommon block, disjoint from $C$, such that each consecutive piece $C\cup B_i\cup B_{i+1}$ is a copy of $C\cup A_0\cup A_1$ over $C$, respecting the coordinate correspondence induced by $\iota$. Moreover the coordinatewise endpoint swap, fixing $C$, is an automorphism of the induced $L_{\leq r}$-structure on $C\cup B_0\cup B_m$.
\end{lemma}
\begin{proof}
Take $m$ copies of the original space. Identify the copy of $C\cup A_1$ in each piece with the copy of $C\cup A_0$ in the next via the coordinate correspondence $\iota^{-1}$. The identifications are isometries. Apply Lemma~\ref{lem:amalg} successively, always amalgamating over $C\cup B_i$ at the $i$th junction. This preserves every consecutive piece.

The final distance is the shortest-path distance in the graph consisting only of the original weighted edges in those pieces. Indeed, each finite edge introduced by an intermediate shortest-path amalgam can be replaced by a path of exactly its weight in the earlier graph; substituting these paths proves the assertion inductively (removing closed segments if necessary does not increase weight). Equivalently, the union graph is a subgraph of the final acyclic graph, and every shortest-path computation can be expanded into it. Off $C$, all its edges stay within a block or join adjacent blocks. Any path from $B_0$ to $B_m$, or in the reverse direction, avoiding $C$ therefore has at least $m$ edges. Its weight is at least $me>r$, by monotonicity and the definition of $e$.

Consequently, for $u,v$ in opposite endpoint blocks and $s\leq r$, $s>0$,
\begin{equation}\label{eq:end}
 d(u,v)\leq s\iff\exists c\in C\ \bigl(d(u,c)\oplus d(c,v)\leq s\bigr).
\end{equation}
For the forward implication a shortest path must meet $C$; split it at one such vertex and use the triangle inequality and monotonicity. The reverse implication is the triangle inequality. This applies to either orientation, including when $C$ is empty (both sides are false). Here the lower bound $me$ uses existence of a least positive element; neither cancellation nor strict increase of the operation is needed. The inequality $me>r$ is the sole growth input in this geometric step.

By the coordinate correspondence, all blocks have identical internal distances and identical directed distances to and from $C$. Let $\sigma$ swap the endpoints by this correspondence and fix $C$. For any opposite-block pair $u,v$, equation \eqref{eq:end} gives
\begin{align*}
 d(\sigma u,\sigma v)\leq s
 &\iff \exists c\in C\ (d(\sigma u,c)\oplus d(c,\sigma v)\leq s)\\
 &\iff \exists c\in C\ (d(u,c)\oplus d(c,v)\leq s)\\
 &\iff d(u,v)\leq s.
\end{align*}
Within-block relations and relations with $C$ are preserved by the isometries; equalities are preserved by bijectivity. Thus $\sigma$ is an automorphism in $L_{\leq r}$ of the endpoint subspace.
\end{proof}

\begin{remark}[Sharpness]\label{rem:sharpchain}
The condition $me>r$ is optimal for a uniform statement. If $me\leq r$, take $C=\varnothing$ and singleton blocks with initial forward distance $e$ and backward distance $\infty$. In any directed space preserving the consecutive copies, the first endpoint has directed distance at most $me$ to the last, by the triangle inequality. Its reverse distance must be infinite. Thus the threshold $R_{me}$ in $L_{\leq r}$ forbids the endpoint swap. This obstruction is independent of the choice of amalgamation.
\end{remark}

\subsection{First-order axioms and the model completion}\label{sec:axioms}
Continue to assume that $\R$ has finite initial segments. The universal theory alone does not express genericity. Since the language can be infinite, a full finite-substructure diagram need not be a single formula. We therefore axiomatize the theory using truncated diagrams, extending the scheme in \cite[Section 3]{KhanakiAdler}; the complete scheme and its proof are given here.

For a finite directed space $A$, let $\delta_{A,r}(\bar x)$ be its complete quantifier-free diagram in $L_{\leq r}$ on a fixed enumeration of distinct vertices, including all inequalities between different coordinates. For each one-point extension $A\subseteq B=A\cup\{b\}$ in $\K_{\R}$ and every $r>0$, include the sentence
\begin{equation}\label{eq:extension}
 \forall\bar x\,\bigl(\delta_{A,2r}(\bar x)\to
 \exists y\,\delta_{B,r}(\bar x,y)\bigr).
\end{equation}
The empty-base case is allowed. Let $T^*$ consist of $U_{\R}$ and all these sentences. For a universal theory $U$, we use the standard model-completion criterion: a theory extending $U$ into a model of which every model of $U$ embeds, and which eliminates quantifiers, is a model completion of $U$.

The scheme is meant to replace the full finite-extension property by first-order sentences of finite length. Its completeness will follow by transferring witnesses between arbitrary models of the scheme, one quantifier at a time, rather than only between tuples of the generic structure.

\begin{theorem}\label{thm:axiom}
$T^*$ is complete and equals $T_{\R}$ in the sense of deductive closure. Every model of $U_{\R}$ embeds into a model of $T_{\R}$, and $T_{\R}$ is the model completion of $U_{\R}$.
\end{theorem}
\begin{proof}
Fix $A\subseteq B$ and realize $B$ in $M_{\R}$ by (U). Lemma~\ref{lem:radius} transfers the truncated one-point extension to any tuple satisfying the antecedent of \eqref{eq:extension}. Hence $M_{\R}\models T^*$.

We prove the same finite-radius transfer between any two models $P,Q\models T^*$. Suppose $\bar a\in P$ and $\bar a'\in Q$ agree on $L_{\leq2r}$. If a witness $b\in P$ repeats a coordinate, transfer it by that equality. Otherwise enumerate the distinct coordinates of $\bar a$ as the base $A$, and let $B$ be the induced subspace on those elements and $b$. The universal axioms guarantee $A,B\in\K_{\R}$. The tuple of corresponding distinct coordinates in $Q$ satisfies $\delta_{A,2r}$, so \eqref{eq:extension} gives a point $b'$ in $Q$ with the required $L_{\leq r}$-type, including inequalities. The same argument in reverse establishes the two-way transfer. Induction on quantifier rank now proves that tuples agreeing in $L_{\leq 2^qr}$ satisfy the same $L_{\leq r}$-formulas of rank at most $q$, even across different models of $T^*$. For the empty tuple this gives agreement on every sentence, since each sentence uses finitely many thresholds. Thus $T^*$ is complete and axiomatizes $T_{\R}$.

Finally, every model of $U_{\R}$ has all its finite subspaces in $\K_{\R}$; its full atomic and negated atomic diagram is finitely satisfiable in $M_{\R}$ by (U). Compactness embeds it into a model of $T_{\R}$. This verifies the embedding condition. The extension condition holds because $U_{\R}\subseteq T^*$, and quantifier elimination was proved in Corollary~\ref{cor:qe}. The model-completion criterion therefore applies.
\end{proof}

\begin{corollary}\label{cor:finitefull}
If $R$ is finite then $T_{\R}$ is $\omega$-categorical. If $R$ is infinite then $T_{\R}$ is not $\omega$-categorical. In both cases, for every set $A$ of real elements in a monster model, $\acl(A)=\dcl(A)=A$.
\end{corollary}
\begin{proof}
For finite $R$, the language is finite relational and quantifier elimination gives finitely many types of each finite arity over the empty set, so the Ryll-Nardzewski theorem applies. For infinite $R$, distinct finite directed distances realized by (U) yield infinitely many distinct complete $2$-types. For the closure assertion, fix a finite parameter set $A$ and $b\notin A$. Repeated strong amalgamation of the space $A\cup\{b\}$ over $A$ yields, for each $k$, $k$ distinct realizations of the full quantifier-free type of $b$ over a copy of $A$. By (U) these finite spaces embed in $M_{\R}$. Quantifier elimination identifies the complete type of the copied $A$ with that of the original $A$ in the monster; by homogeneity transport these copies over $A$. Quantifier elimination also gives the same complete type for all $k$ points over $A$. Hence $b$ is not algebraic over $A$. Finite character gives the result for arbitrary $A$.
\end{proof}

\subsection{Single-threshold reducts and reachability}\label{sec:reduct}
The single-threshold statements below hold for arbitrary nontrivial countable distance monoids; the final proposition on reachability is restricted to finite initial segments. The composition law yields information not only about the full theory but also about its reducts. The non-elimination result for Adler's single-relation reduct and the analysis of its reachability relation in \cite[Section 6]{KhanakiAdler} are included as special cases of the results below.

At a single threshold, the essential question is whether a two-edge path gives a genuinely new relation. If the threshold is idempotent, composition adds no new radius and the generic partial order appears; otherwise the two-edge path distinguishes pairs that the single atomic predicate cannot distinguish.

\begin{theorem}[Single-threshold quantifier elimination]\label{thm:single}
For every $r>0$, the following are equivalent:
\begin{enumerate}
\item $T_{\R}\upharpoonright\{R_r\}$ eliminates quantifiers;
\item $r\oplus r=r$.
\end{enumerate}
If these conditions hold, the reduct is the theory of the countable generic strict partial order.
\end{theorem}
\begin{proof}
The equivalence of (1) and (2) is the case $F=\{r\}$ of Theorem~\ref{thm:cut-qe}: closure under addition is exactly $2r=r$, and in that case the residual of $I_r$ by itself is $I_r$ (any $u\leq r$ satisfies $u\oplus r=r$, whereas $u>r$ cannot). For the identification of the reduct with the generic partial order we give the actual one-point extension argument.

Suppose $2r=r$. Then $R_r$ is a strict partial order by weighted transitivity. Every finite strict partial order can be realized as an induced $R_r$-substructure: assign distance $r$ to comparable pairs in the forward direction and $\infty$ to all other distinct ordered pairs. The triangle inequality uses $2r=r$.

We verify the extension property for this reduct. Given a finite subset $A$ of $M_{\R}$ and a one-point extension of its $R_r$-order by a new point $v$, keep the full weighted digraph on $A$ and add edges of weight $r$ to and from $v$ as specified by the extended order. Any passage $u\to v\to w$ implies $R_r(u,w)$ in the prescribed order by transitivity. Thus $u,w$ are distinct and the passage compresses to an old edge of weight at most $r=2r$. A simple cycle through $v$ would then compress to a nonempty closed walk in the acyclic old graph, and a two-edge cycle is excluded by irreflexivity of the prescribed order. Any path between old vertices using $v$ compresses to an old path of no greater weight by monotonicity, so no old distance is decreased or made finite. Direct old edges give the reverse inequality. If a new path involving $v$ has weight at most $r$, all of its edges have weight at most $r$. Every such edge is a relation in the prescribed order, so the endpoints are related in the order by transitivity. Conversely the prescribed relations involving $v$ hold by construction. Hence shortest-path completion followed by (E) realizes precisely the one-point extension of the $R_r$-order over $A$. This proves that the reduct is countable, universal and ultrahomogeneous for finite strict partial orders, by the standard back-and-forth argument, and is their Fra\"iss\'e limit. Its finite relational language and homogeneity give quantifier elimination (or directly, the one-point extension property transfers quantifier-free types and eliminates one existential quantifier at a time).
\end{proof}

\begin{remark}
If $r$ is not idempotent but its multiples eventually stabilize at an idempotent $t$, its single-threshold reduct has SOP because $R_t=(R_r)^n$ for some $n$. Thus failure of quantifier elimination in the single-threshold language is not by itself equivalent to NSOP.
\end{remark}

\begin{corollary}\label{cor:adler}
For the additive monoid $R=\N_0$, the full theory is a definitional expansion of its $R_1$-reduct; the latter has NSOP, FFSOP and $\mathrm{TP}_2$, but does not eliminate quantifiers. More generally the same definitional expansion statement holds for any monoid generated by a single positive element $e$.
\end{corollary}
\begin{proof}
Every finite positive threshold in such a monoid is of the form $ne$. Apply the composition law. For $\N_0$, no positive idempotents exist, and $2>1$. The remaining claims follow from Theorems~\ref{thm:main}(3), \ref{thm:single}, \ref{thm:tp2} and Proposition~\ref{prop:ffsop}.
\end{proof}

\begin{proposition}\label{prop:closure}
Assume finite initial segments. In a monster model let $P(x,y)$ mean that $R_r(x,y)$ holds for some $r>0$ (equivalently $x\ne y$ and $d(x,y)<\infty$ in the recovered distance space). Then $P$ is an ind-definable strict partial order with infinite chains. If $R$ is infinite, it is not type-definable even with a small set of parameters. If $R$ is finite with greatest element $t$, then $P=R_t$. In the NSOP case, $P$ is the transitive closure of each $R_r$ ($r>0$).
\end{proposition}
\begin{proof}
The formula $P=\bigcup_{r>0}R_r$ and the universal axioms give ind-definability, irreflexivity and transitivity. Proposition~\ref{prop:ffsop} supplies an infinite chain. In the finite case the union is $R_t$. In the infinite case, if a partial type $\pi(x,y)$ over a small set of parameters defined $P$, saturation would imply that $\pi(x,y)\cup\{\neg R_r(x,y):r>0\}$ is inconsistent. Compactness and monotonicity of the thresholds give some $s$ with $P\subseteq R_s$. Since $R$ has no greatest element, choose $t>s$ and use (U) to realize a pair of forward distance $t$, contradicting this inclusion. Finally, in the NSOP case the multiples of any $r>0$ are cofinal by Lemma~\ref{lem:algebra}, so the composition law identifies $P$ with the transitive closure of $R_r$.
\end{proof}
This last assertion concerns this particular ind-definable order only. It does not establish the absence of other type-definable orders, or elimination of hyperimaginaries.

\section{Finite approximations and locality}\label{sec:approx-local}
\subsection{Finite truncations and non-finite axiomatizability}\label{sec:trunc}
In this subsection assume finite initial segments. We show that the NSOP theories of this family can be approximated by SOP theories in the same finite threshold language. In particular, the phenomenon is not confined to the single example over $\N_0$. All the approximating generic structures are infinite, although their distance monoids are finite.

\begin{definition}
For $c\in R^+$ let $\R^{[c]}$ be the finite distance monoid with universe $[0,c]$, the inherited order and zero, and operation
\[
 u\oplus_c v=\min\{u\oplus v,c\}.
\]
As before, adjoin a new absorbing point $\infty$ distinct from $c$. Denote its directed generic structure by $M^{[c]}$ and its complete theory by $T^{[c]}$.
\end{definition}
The operation $\oplus_c$ is monotone, commutative, and has identity zero. For associativity, if $u\oplus v\geq c$, then $(u\oplus_c v)\oplus_c w=c$ and also $\min\{u\oplus v\oplus w,c\}=c$ by monotonicity; if $u\oplus v<c$, the same identity is immediate. Thus both associations equal $\min\{u\oplus v\oplus w,c\}$. For any finite list of weights in $[0,c]$, its capped sum is the minimum of its original sum and $c$. Consequently, if that capped sum is strictly less than $c$, it equals its original sum. The operation $\oplus_c$ agrees with $\oplus$ whenever the latter sum is at most $c$. In particular $c\oplus_c c=c$, and the full theory $T^{[c]}$ has SOP.

For $h<c$, the symbols of $L_{\leq h}$ in the original and truncated language are identified by their common labels. We compare types only in these common symbols, not in the full languages.

Capping the weights changes long paths, but it should not change the information needed for a formula of small quantifier rank. The next lemma makes this precise for one new vertex: the same path-compression argument works on either side of the cap as long as the doubled radius stays strictly below it.

\begin{lemma}[Transfer between the original and truncated spaces]\label{lem:trunc-transfer}
Let $h>0$ and suppose $2h<c$. Let $P,Q$ be $M_{\R},M^{[c]}$ in either order. If $\bar a\in P$ and $\bar a'\in Q$ have the same quantifier-free $L_{\leq 2h}$-type, then for each $b\in P$ there is $b'\in Q$ such that the extended tuples agree on $L_{\leq h}$.
\end{lemma}
\begin{proof}
As in Lemma~\ref{lem:radius}, a repeated coordinate is handled by equality, so assume $b$ is new. Let $A,A'$ be the two finite bases. Keep the full weighted digraph on $A'$ in $Q$'s distance monoid. Add a fresh vertex $v$ and edges to and from the corresponding coordinates whenever their distance to or from $b$ in $P$ is at most $h$, with the exact weights from $P$. These labels all belong to the common initial segment.

A passage from $u'$ through $v$ to $w'$ has weight $t\leq 2h<c$. Both monoid operations give the same weight $t$. Its source counterpart forces $R_t(u,w)$ in $P$ by the triangle inequality, hence $R_t(u',w')$ in $Q$ by agreement on $L_{\leq 2h}$. The endpoints are distinct, since the source space is directed. This gives compression to an old edge in $Q$. As in Lemma~\ref{lem:radius}, compression excludes directed cycles and preserves all old distances under shortest-path completion, including infinite ones. These conclusions concern the actual metric of $Q$, regardless of which monoid it uses.

To check the relations at radii $s\leq h$ involving the new vertex, direct edges give the required positive relations. Conversely, any path of weight at most $s$ has every edge of weight at most $h$. All old edges on it correspond to exact weights in $P$, by agreement on the common thresholds. The new edge at $v$ corresponds by construction to an edge at $b$. The two operations give the same total weight for the path: if either total is at most $h<c$, truncation cannot have altered it. Translating the path to $P$ gives the required relation in $P$. Thus the entire quantifier-free $L_{\leq h}$-type is correct. Apply (E) in $Q$ to realize this finite extension over $A'$. The argument is symmetric in which of the original and truncated structures is the source.
\end{proof}

\begin{theorem}[Bounded-rank approximation]\label{thm:trunc-rank}
Let $r>0$ and $q\geq0$, and take $c>2^qr$. If tuples in $M_{\R}$ and $M^{[c]}$ have the same quantifier-free $L_{\leq 2^qr}$-type, they agree on all $L_{\leq r}$-formulas of quantifier rank at most $q$. In particular the two structures satisfy exactly the same $L_{\leq r}$-sentences of rank at most $q$.
\end{theorem}
\begin{proof}
For rank zero this is immediate. Suppose it is proved for rank $q$, and assume the hypotheses with $q+1$. For an existential formula $\exists y\,\theta(\bar x,y)$ with $\theta$ of rank at most $q$, a witness in one structure transfers to a tuple agreeing on $L_{\leq 2^qr}$ in the other, by Lemma~\ref{lem:trunc-transfer} with $h=2^qr$. Its hypotheses hold because $2h=2^{q+1}r<c$. The induction hypothesis applies to $\theta$. Transfer works in both directions. Boolean combinations and negation preserve the conclusion; a universal quantifier is dealt with by negation and an existential quantifier. This proves the assertion by induction (or, within each rank, by structural induction for Boolean operations). The assertion for sentences follows on taking the empty tuple.
\end{proof}

\paragraph{Preservation of the universal theory.}
Let $F\subseteq R^+$ be finite and nonempty, $r=\max F$, and $c>r$. The structures $M_{\R}\upharpoonright L_F$ and $M^{[c]}\upharpoonright L_F$ have the same age and hence the same universal theory.
Indeed, on a finite directed $\R$-space replace each finite distance $d$ by $\min(d,c)$, leaving infinite distances infinite. The cap map preserves the monoid operation (with the extended absorbing element), the diagonal and directedness; it therefore preserves the triangle inequality. Since $c>r$, every relation in $L_F$ is unchanged. This gives one inclusion of ages by (U).

Conversely, every directed $\R^{[c]}$-space is already a directed $\R$-space with the very same distances: $u\oplus_c v\leq u\oplus v$ for finite summands, and both operations use the absorbing element $\infty$. The capped triangle inequality therefore implies the original one. By (U) this gives the reverse inclusion of ages. Equality of ages implies equality of universal theories, since a failure of a universal sentence in a relational language is witnessed on a finite substructure.

The purpose of the approximation is to change the global order property while leaving any prescribed finite collection of sentences unchanged. Taking larger finite caps produces definable strict orders, yet the bounded-rank comparison makes these theories converge to the NSOP reduct. Preserving the universal theory strengthens the obstruction to finite axiomatizability.

\begin{theorem}[SOP approximants in a fixed reduct]\label{thm:nonfinite}
Suppose $T_{\R}$ is NSOP. Let $F\subseteq R^+$ be a nonempty finite set and $L_F=\{R_r:r\in F\}$. Then there is a sequence of complete $L_F$-theories $S_n$, obtained from caps depending only on $r=\max F$, each having SOP already in the single predicate $R_r$, such that
\[
 S_n\longrightarrow T_{\R}\upharpoonright L_F
\]
in the logic topology (eventual agreement on each sentence). More precisely, these theories can be chosen to agree with $T_{\R}\upharpoonright L_F$ on all sentences of quantifier rank at most any prescribed finite bound, for all sufficiently large $n$. For all sufficiently large $n$, $S_n$ has the same universal theory as $T_{\R}\upharpoonright L_F$. In particular $T_{\R}\upharpoonright L_F$ is not finitely axiomatizable even relative to its universal theory in $L_F$.
\end{theorem}
\begin{proof}
Let $r=\max F$. By Theorem~\ref{thm:main}(3) and Lemma~\ref{lem:algebra}, the multiples $nr$ are cofinal and unbounded in $R$: indeed $nr\geq ne$. Take $c_n=nr$ and set $S_n=T^{[c_n]}\upharpoonright L_F$ for $n\geq1$; all labels in $F$ are present in the truncated language. In the capped monoid the $n$-fold sum of $r$ equals $c_n$. By Lemma~\ref{lem:composition} for that monoid, $R_{c_n}$ is definable in the single predicate $R_r$ by $n$-fold composition. It is transitive because $c_n$ is idempotent, irreflexive, and has an infinite chain by Proposition~\ref{prop:ffsop}. Therefore each $S_n$ has SOP already in $\{R_r\}$.

Given a rank bound $q$, eventually $c_n>2^qr$, so Theorem~\ref{thm:trunc-rank} proves the asserted agreement. It follows that every sentence of the limit theory is eventually in $S_n$, and every sentence outside it is eventually outside $S_n$. For all sufficiently large $n$, $c_n>r$, so the age argument above gives the same universal theory. If a finite set of sentences in $L_F$, together with the universal theory of $T_{\R}\upharpoonright L_F$, axiomatized $T_{\R}\upharpoonright L_F$, then all those sentences and all the universal consequences would belong to $S_n$ for all sufficiently large $n$. This would force equality of the complete theories, contradicting the fact that the reduct is NSOP whereas $S_n$ has SOP. Thus no such relative finite axiomatization exists.
\end{proof}

\begin{corollary}[Adler's single-relation theory]\label{cor:adler-nfa}
Let $M=M_{(\N_0,+)}$, and for $k\geq1$ let $M_k$ be the generic directed space for $\{0,\ldots,k\}$ with addition $u\oplus_k v=\min(u+v,k)$. Then
\[
 \operatorname{Th}(M_k\upharpoonright\{R_1\})
 \longrightarrow \operatorname{Th}(M\upharpoonright\{R_1\}).
\]
For every $q\geq0$ and $k>2^q$ the two structures agree on all sentences of quantifier rank at most $q$ in $\{R_1\}$. Each approximating reduct has SOP, while the limit reduct is NSOP with FFSOP and $\mathrm{TP}_2$. Hence Adler's single-relation theory is not finitely axiomatizable, even relative to its universal theory.
\end{corollary}
\begin{proof}
Apply Theorems~\ref{thm:trunc-rank} and \ref{thm:nonfinite} with $r=1$, and use Corollary~\ref{cor:adler}. For $k=1$ the reduct is the generic strict partial order by Theorem~\ref{thm:single}. In each truncated theory the order is the relation $(R_1)^k$, whereas in the untruncated theory no finite stage of the reachability relation is transitive.
\end{proof}

\begin{remark}
All these theories have FFSOP and $\mathrm{TP}_2$, so the approximation separates SOP from NSOP even inside the common class of theories with these two properties. Equivalently, for the fixed finite language $L_F$, the NSOP theory in Theorem~\ref{thm:nonfinite} is a point in the closure of the SOP theories. This statement uses no change of signature and does not identify the two monoid operations globally. No finite collection of sentences of the reduct can distinguish it from all the SOP approximants, even if the entire universal theory is imposed. In Adler's single-relation case that universal theory is precisely the theory of directed graphs without finite directed cycles: every finite acyclic digraph becomes a directed $\N_0$-space by assigning unit weights to its edges and taking shortest-path distances, with $R_1$ exactly the original edge relation. Thus the relative non-finite axiomatizability here is over the natural acyclicity axioms themselves.
\end{remark}

\subsection{Additive real distance sets}\label{sec:additive}
By Corollary~\ref{cor:cut-consequences}, cones of all nonzero countable ordered abelian groups give NSOP theories with QE. Here we restrict to subgroups of the reals to obtain additional quantitative transfer, finite approximations, and locality results. Let $G\ne\{0\}$ be a countable additive subgroup of $\mathbb R$, and let $R=G\cap[0,\infty)$ with ordinary addition and order. We continue to adjoin a distinct absorbing element $\infty$ and use the directed axioms \eqref{ax:zero}--\eqref{ax:dir}. In particular, $G$ may be dense; then there are infinitely many threshold symbols below every positive radius. Each distance of a finite $R$-space is an actual member of $R$ or $\infty$. We do not identify arbitrary models of the threshold theory with such spaces: nonprincipal threshold cuts can occur. For example, over $\mathbb Q_{\geq0}$, the requirements $\neg R_s(x,y)$ for rational $0<s<\sqrt2$ and $R_t(x,y)$ for rational $t>\sqrt2$, together with $x\ne y$, are finitely satisfiable by rational-valued two-point spaces, but no rational distance realizes them all. Compactness realizes this cut in an elementary extension. All geometric constructions below take place in the countable generic structures.

For a finite set $F$ of positive thresholds, write $L_F=\{R_f:f\in F\}$. Two tuples of the same length (possibly in different structures) \emph{agree on $F$} if they agree on all coordinate equalities and on the truth values of $R_f(a_i,a_j)$ for every $f\in F$ and every ordered pair of coordinate indices $i,j$. This is precisely equality of quantifier-free $L_F$-types; in particular, agreement on $D(F)$ below includes both positive and negative instances.

Existence of the generic structures is Proposition~\ref{prop:fraisse}. We use two complementary cross-monoid transfer statements below. The one-point lemma controls extension of tuples and hence bounded quantifier rank; the subsequent age-reduction lemma compares the entire finite ages in a fixed threshold reduct. They share a path-compression argument, but neither implies the other in the form needed here.

\begin{lemma}[Finite sets of thresholds]\label{lem:finite-support}
Let $P,Q$ be nontrivial countable additive submonoids of $[0,\infty)$, and let $F$ be a nonempty finite set of positive real thresholds. Put
\[
 D(F)=F\cup\{u+v:u,v\in F\}\cup\{t-u:t,u\in F,\ t>u\}.
\]
Assume $D(F)\subseteq P\cap Q$. If $\bar a$ in $M_P$ and $\bar a'$ in $M_Q$ agree on $D(F)$, then for every $b\in M_P$ there is $b'\in M_Q$ such that $(\bar a,b)$ and $(\bar a',b')$ agree on $F$. The same assertion holds with source and target interchanged. Only the displayed two-term sums and positive differences are used; no entire initial segment is required.
\end{lemma}
\begin{proof}
Use $M_P,M_Q$ to denote the two generic structures, with $P,Q$ their distance sets. Such generic structures exist by the finite amalgamation argument just given. Write $\bar a,\bar a'$ for the matching tuples. If the source witness $b$ is a coordinate of $\bar a$, transfer the equality. Otherwise write $A,A'$ for their ranges and $u\mapsto u'$ for the coordinate bijection. Keep every old edge in $A'$ with its true weight and adjoin a new point $v$. For each ordered pair involving $b$ and a point of $A$ for which at least one threshold of $F$ holds, add the corresponding edge involving $v$ with weight the least such threshold $w\in F$. Do not add an edge if no threshold holds.

Every passage $u'\to v\to z'$ has weight $w_1+w_2$, for $w_1,w_2\in F$. Its endpoints are distinct by directedness of the source. The corresponding original pair satisfies $R_{w_1+w_2}(u,z)$ by the triangle inequality, so the matching pair in $A'$ satisfies it by agreement on $D(F)$. Compression to an old edge preserves old distances and excludes cycles exactly as in Lemma~\ref{lem:radius}: a simple cycle through $v$ would give a nonempty closed old walk, and a two-edge cycle cannot occur. Thus the shortest-path completion extends the old $Q$-space.

All required positive $F$-relations involving $v$ hold by construction. Conversely, suppose a new distance from or to $v$ is at most $t\in F$. A shortest path consists of the new edge of weight $w\in F$ and an old segment, possibly empty. If the old segment is empty, $w\leq t$ and the source pair satisfies the same threshold. Otherwise its distinct endpoints have old distance at most $t-w$ by the triangle inequality. In this case $t>w$, since a nonempty path has positive weight. The threshold $t-w$ belongs to $D(F)$, so the matching old pair in $A$ has distance at most $t-w$. The source edge adjacent to $b$ has distance at most $w$, and the source triangle inequality yields the desired threshold $t$ in the correct orientation. This proves preservation of negative relations as well. Property (E) for $M_Q$ realizes the completed extension over $A'$. The argument is symmetric in the two generic structures.
\end{proof}

\paragraph{Iterated transfer.}
Set $F_0=F$ and $F_{j+1}=D(F_j)$. If $F_q\subseteq P\cap Q$, tuples in $M_P$ and $M_Q$ agreeing on $F_q$ agree on every $L_F$-formula of quantifier rank at most $q$. At rank zero this is the definition of agreement. At rank $j>0$, a witness for an existential formula transfers in either direction to extended tuples agreeing on $F_{j-1}$ by Lemma~\ref{lem:finite-support}; the induction hypothesis applies to the matrix. Negation and Boolean combinations are handled by structural induction at each rank, and universal quantifiers by negation. In particular, on the empty tuple we obtain agreement on all $L_F$-sentences of rank at most $q$.

The preceding lemma is a one-point extension transfer: it preserves the truth of formulas of bounded quantifier rank after iterating the finite support operation. The next statement has a different conclusion. It identifies the entire finite relational ages in the fixed reduct, which is what the approximation argument requires; it is not another formulation of the same one-point assertion.

\begin{supportreduction}
Let $R$ be a nontrivial countable additive submonoid of $[0,\infty)$ and let $F\subseteq R^+$ be finite and nonempty. If $H$ is the additive submonoid generated by $F$, then
\[
\operatorname{Age}(M_R\upharpoonright L_F)
=\operatorname{Age}(M_H\upharpoonright L_F).
\]
Moreover $T_R$ is NSOP (whether or not it eliminates quantifiers).
\end{supportreduction}
\begin{proof}
First, each finite $H$-space is an $R$-space with the same distances; thus any finite tuple in $M_H$ admits a copy in $M_R$ preserving all $F$-relations. Second, every finite $R$-space $A$ can be replaced on its very same underlying set by an $H$-space with the same $F$-relations. Indeed, put an edge $u\to v$ for each distinct pair satisfying some threshold in $F$ and give it the least such threshold as weight. The graph is acyclic, since each edge was a finite directed distance in $A$. Each path weight is at least the original directed distance between its endpoints, by the original triangle inequality and monotonicity. Taking shortest-path distances in $H$ cannot introduce any new $F$-relation. Every original positive $F$-relation remains true because of its direct edge. This proves the reverse inclusion of ages, including preservation of equality and negative relations.

For the NSOP assertion, every additive submonoid of $[0,\infty)$ satisfies the strict growth condition in Corollary~\ref{cor:cut-consequences}(2). Thus NSOP follows from the general theorem, even without assuming quantifier elimination. The equality of ages proved here is independently needed for the approximation argument below.
\end{proof}

\begin{theorem}[Additive real distance sets]\label{thm:additive}
For every nonzero countable additive subgroup $G\leq(\mathbb R,+)$ and $R=G\cap[0,\infty)$:
\begin{enumerate}
\item $T_R$ eliminates quantifiers. For every $r\in R^+$ and $q\geq0$, every $L_R$-formula of quantifier rank at most $q$ using only thresholds at most $r$ is equivalent modulo $T_R$ to a quantifier-free formula using only thresholds at most $2^qr$. This bound is optimal; each formula uses only finitely many thresholds.
\item $T_R$ is NSOP and has FFSOP, IP and $\mathrm{TP}_2$, with the same witnesses as in Subsection~\ref{sec:tp2} at every positive radius.
\item Every nonempty finite threshold reduct of $T_R$ is a limit of SOP theories of finite capped additive monoids, in the fixed reduct language and with the same universal theory. Consequently it is not finitely axiomatizable even relative to its universal theory.
\end{enumerate}
\end{theorem}
\begin{proof}
For (1), Lemma~\ref{lem:finite-support} replaces the finite-radius transfer: an existential formula with a quantifier-free matrix supported on $F$ is determined by the finitely many possible $D(F)$-types without quantifiers of its free tuple. The finite disjunction argument of Corollary~\ref{cor:qe} gives a quantifier-free equivalent. At a step involving only equality, use $\{r\}$ as an auxiliary set of thresholds, where $r>0$ is the radius in the statement. Since $\max D(F)\leq 2\max F$, the same induction gives the bound $2^qr$. The composition proof in Lemma~\ref{lem:composition} uses only a finite one-point extension and remains valid. Thus the rank-$q$ formula expressing $2^q$-fold composition has threshold $2^qr$, and pairs with forward distances $2^qr$ and $\infty$ show that no smaller threshold support can suffice. This proves sharpness even when there are infinitely many smaller thresholds.

For (2), apply Corollary~\ref{cor:cut-consequences}(3), or its growth criterion in (2), and the uniform witnesses in Subsection~\ref{sec:tp2}.

For (3), let $F\subseteq R^+$ be finite and nonempty. Define $F_0=F$ and $F_{j+1}=D(F_j)$, and for each $n\geq1$ let $H_n$ be the additive submonoid generated by $F_n$. These sets of generators are finite; the differences belong to $R$ because $R$ is the nonnegative cone of a group. As before, $H_n$ has finite initial segments and no positive idempotents. The iterated transfer following Lemma~\ref{lem:finite-support} applies with $P=R$, $Q=H_n$ and $q=n$, since $F_n\subseteq H_n\cap R$. On empty tuples it gives agreement of $M_R$ and $M_{H_n}$ on all $L_F$-sentences of rank at most $n$.

Let $r=\max F$ and define the positive integer $k_n=2^{n}+1$ (the exponential power of two plus one). Since $r\in F\subseteq F_n$, the capping level
\[
 c_n=k_nr=(2^{n}+1)r>2^{n}r
\]
is in $H_n$. In particular the strict hypothesis $c>2^qr$ of Theorem~\ref{thm:trunc-rank} holds with $q=n$ and $c=c_n$. Hence the generic capped space agrees with $M_{H_n}$ on all $L_F$-sentences of rank at most $n$. The element $c_n$ is idempotent for the capped operation; by Lemma~\ref{lem:composition}, $R_{c_n}=(R_r)^{k_n}$ is a definable transitive irreflexive relation in the reduct, with an infinite chain by Proposition~\ref{prop:ffsop}. Thus the reduct has SOP. Consequently the complete theories of these capped reducts converge to $T_R\upharpoonright L_F$. The age assertion of the finite-support reduction lemma gives equality of the ages of $M_R$ and $M_{H_n}$ in $L_F$: the monoid generated by $F$ is contained in $H_n\subseteq R$, so their reduct ages lie between the two equal ages in that lemma, and the age argument of Subsection~\ref{sec:trunc} gives equality with the capped age since $c_n>r$. Hence the approximants and the limit have the same universal theory. If a finite list of further sentences axiomatized the limit relative to its universal theory, its bounded quantifier rank would force all sufficiently late approximants to be models of that same complete theory, contrary to SOP versus NSOP. This proves (3).
\end{proof}

In particular $R=\mathbb Q_{\geq0}$ and $R=(\mathbb Z+\sqrt2\,\mathbb Z)\cap[0,\infty)$ give examples with dense sets of finite distances and no least positive weight. Their NSOP and QE now follow from the unrestricted theorem; what is additional here is the sharp numerical bound, the cross-monoid comparison, and the finite SOP approximation. The explicit model-completion axiomatization of Subsection~\ref{sec:axioms} remains restricted to finite initial segments.

There is also a question about the information retained by a reduct: can it detect distances belonging to the ambient group but not to the subgroup generated by its named thresholds? The iterated transfer argument gives agreement on formulas of every finite rank, while the residual identity recovers positive differences of named sums. Together they answer this question.

\begin{proposition}[Locality and definability of additive thresholds]\label{prop:additive-locality}
Let $G,G'$ be nonzero countable additive subgroups of $\mathbb R$, with nonnegative cones $R,R'$, and let $F\subseteq G\cap G'\cap(0,\infty)$ be finite and nonempty. The theory $T_R\upharpoonright L_F$ depends only on the named real thresholds $F$, not on the ambient group. Precisely,
\[
 T_R\upharpoonright L_F=T_{R'}\upharpoonright L_F.
\]
Moreover, if $H=\sum_{f\in F}\mathbb Z f$ and $S=H\cap[0,\infty)$, the full theory $T_S$ is a definitional expansion of this common reduct theory. In particular the reduct does not depend on the ambient additive group, once its named thresholds have been fixed.
\end{proposition}
\begin{proof}
For the first assertion put $F_0=F$ and $F_{j+1}=D(F_j)$. All these finite sets lie in $G\cap G'\cap(0,\infty)$ by closure under sums and differences. Iterated transfer after Lemma~\ref{lem:finite-support} on empty tuples therefore gives agreement of the two reducts on sentences of each finite quantifier rank. Taking $G'=H$ identifies their common theory with the $L_F$-reduct of $T_S$.

To prove the definitional expansion claim, we first record a difference identity for any nonnegative cone of a countable additive subgroup of $\mathbb R$. For $t>u>0$ in the cone, we have
\begin{equation}\label{eq:threshold-difference}
 R_{t-u}(x,y)\ \longleftrightarrow\
 x\ne y\ \land\ \forall z\,\bigl(R_u(y,z)\to R_t(x,z)\bigr).
\end{equation}
This is the residual identity \eqref{eq:cut-res} for $I_u\Rightarrow I_t=I_{t-u}$. In particular $R_1$ is definable from $R_2,R_3$ by taking $t=3$, $u=2$.

Every $h\in S\setminus\{0\}$ is an integer linear combination of members of $F$ with positive value, hence can be written as $h=t-u$, where $t,u$ are finite sums of members of $F$, allowing the empty sum $u=0$. Here $t>u$. The composition law of Lemma~\ref{lem:composition}, valid for ordinary addition by the same finite-extension proof, defines $R_t$ and, when $u>0$, $R_u$ from the predicates in $L_F$. If $u=0$, this already defines $R_h$; otherwise \eqref{eq:threshold-difference} defines it. Thus every threshold of $S$ is explicitly definable without parameters in $L_F$. This proves that $T_S$ is a definitional expansion of its reduct, which by the first assertion is the common complete theory in $L_F$.
\end{proof}

\begin{corollary}[Single and commensurable thresholds]\label{cor:commensurable}
In the setting of Theorem~\ref{thm:additive}, for any $r>0$ the complete theory of $M_R\upharpoonright\{R_r\}$, after renaming $R_r$ as $R_1$, is exactly Adler's single-relation theory. More generally, suppose $F$ is a nonempty finite set of commensurable positive thresholds, meaning that the ratio of any two members of $F$ is rational. Then $T_R\upharpoonright L_F$ is definitionally equivalent (on the same underlying sort) to Adler's single-relation theory.
\end{corollary}
\begin{proof}
The subgroup $H$ generated by a finite commensurable set $F$ is cyclic, of the form $g\mathbb Z$ for some $g>0$. To see this, fix $f_0\in F$, choose a common denominator $m$ for the rational ratios $f/f_0$, and write $f=(f_0/m)n_f$ with $n_f\in\mathbb N$. Then $g=(f_0/m)\gcd\{n_f:f\in F\}$ generates $H$. In particular $g\in G$ and $S=g\mathbb N_0$. Proposition~\ref{prop:additive-locality} identifies the $L_F$-theory with the reduct of $T_S$ and shows that $R_g$ is definable in that reduct. Conversely each $f\in F$ is $k_fg$ for some positive integer $k_f$, so its predicate is definable from $R_g$ by finite composition. The scaling $ng\mapsto n$ is an ordered-monoid isomorphism from $S$ to $(\mathbb N_0,+)$; it induces an isomorphism between $M_S$ and the generic integer-valued structure $M_{\N_0}$ after relabelling thresholds. By this identification and Corollary~\ref{cor:adler}, the $R_g$-theory after renaming is Adler's single-relation theory (as defined in Section~1). The earlier exposition \cite[Section 6]{KhanakiAdler} discusses that integer-valued reduct, but is not needed for this identification. The definitions in both directions hold in a common definitional expansion. For $F=\{r\}$ we have $g=r$, so only renaming is needed.
\end{proof}

\begin{remark}
Corollary~\ref{cor:commensurable} concerns complete theories, not an isomorphism assertion about the reducts of the countable generic structures. In particular, the proof of elementary equivalence uses bounded-rank transfer, not a back-and-forth preserving all infinitely many distances at once. No countable categoricity is asserted for the reducts. The proposition also identifies the correct setting for noncommensurable finite threshold sets: their generated additive subgroup need not be cyclic, and no reduction of those theories to Adler's single predicate follows from this argument.
\end{remark}

\paragraph{Minimality of the finite support.}
For precision, a finite set $E\subseteq R^+$ has the \emph{uniform one-point transfer property} for $F$ if, whenever tuples $\bar a$ in $M_R$ and $\bar a'$ in another copy of $M_R$ agree on $E$, every one-point extension $(\bar a,b)$ can be matched by an extension $(\bar a',b')$ agreeing on $F$, and conversely. For a group cone $R$ as above, $D(F)$ is the smallest such finite support under inclusion. Indeed, each $R_h$ for $h\in D(F)$ is definable in $L_F$ by a formula of quantifier rank at most one: thresholds in $F$ are atomic, sums use the composition law, and positive differences use \eqref{eq:threshold-difference}. Suppose that $E$ has the uniform one-point transfer property but omits $h\in D(F)$. The one-point transfer property, applied with the pair $(x,y)$ as the base tuple and a witness for the negation of the rank-one formula defining $R_h(x,y)$, shows that the truth of $R_h$ is invariant under agreement on $E$. By (U), choose pairs with forward distances $h$ and $k>h$, respectively, and reverse distances $\infty$, where $k$ is the least member of $E$ above $h$ if one exists, and $k=2h$ otherwise. These pairs agree on $E$ but disagree on $R_h$, a contradiction. Thus $D(F)\subseteq E$. This minimality concerns uniform transfer; for a particular formula a smaller support can of course suffice.

\section{Reachability and further questions}\label{sec:general-graphs}
\subsection{From a witness of FFSOP to a directed space}
The preceding classification concerns generic directed-space theories and their threshold reducts. This section isolates what can and cannot be transferred to an arbitrary FFSOP witness.

Let $E(x,y)$ be a parameter-free FFSOP witness on a fixed finite tuple sort (or a definable domain therein). For $n\geq1$ let $P_n^E(x,y)$ assert the existence of an $E$-path of positive length at most $n$. On the domain of the witness the minimum positive path length, with $\infty$ for no path and zero on the diagonal, gives a directed space over $(\mathbb N_0,+)$. Acyclicity follows from FFSOP. This construction uses only finite $E$-paths and equality on the domain of the witness; it need not capture other definable relations of the ambient theory.

\begin{remark}[A general reachability criterion]\label{prop:graph-reachability}
A complete theory is NSOP exactly when $P_n^E\subsetneq P_{n+1}^E$ for every FFSOP witness $E$ and every $n\geq1$. Indeed, equality at one stage implies by induction that $P_n^E$ is the transitive closure of $E$, hence a definable strict order with an infinite chain. Conversely a definable strict order, made parameter-free by the trick in Section 1, is a witness with $P_1^E=P_2^E$.
\end{remark}

This reformulation requires checking every witness; unbounded distances for just one witness do not suffice. Indeed, start with Adler's single-relation generic structure, and expand it by an arbitrary infinite linear order on the same underlying set. The distinguished graph and all its path distances are unchanged, while the expansion has SOP. Consequently no criterion depending only on that single graph can decide NSOP of arbitrary ambient expansions.

The following criterion concerns the graph theory itself. The class in the hypothesis records distances in ambient models, not the internal path lengths of finite induced edge graphs.

\begin{proposition}[A distance-sensitive sufficient condition]\label{prop:graph-sufficient}
Let $M=(M,E)$ be an acyclic digraph, and let $S=\operatorname{Th}(M^d)$, where $M^d=(M,(P_n^E)_{n\geq1})$ is its definitional distance expansion. Let $\mathcal A$ consist of finite induced distance spaces in models of $S$, using their ambient path distances in $\N_0\cup\{\infty\}$. Suppose:
\begin{enumerate}
\item $S$ eliminates quantifiers;
\item whenever $C\cup A_0\cup A_1\in\mathcal A$ has pairwise disjoint blocks and an isometry $C\cup A_0\cong_C C\cup A_1$, the successive shortest-path chain amalgam of any positive finite number of consecutive copies, as constructed in Lemma~\ref{lem:end}, is isometric to a finite subset of a model of $S$.
\end{enumerate}
Then $\operatorname{Th}(M,E)$ is NSOP.
\end{proposition}
\begin{proof}
Acyclicity and the defining equivalences for all $P_n^E$ hold in every model of $S$. Thus its finite induced spaces have actual integer-valued path distances or $\infty$ and satisfy the directed distance axioms. By definitional equivalence it suffices to show that $S$ is NSOP.

Suppose $\rho(\bar x,\bar y;\bar c)$ defines a strict order with an infinite chain in a monster model of $S$, absorbing any domain restriction into $\rho$. Let $G(\bar z)$ express irreflexivity and transitivity of $\rho(-,-;\bar z)$. By (1), take a quantifier-free equivalent $\theta$ of $\rho$ supported on thresholds at most $N$, with $N\geq1$. Choose a $\bar c$-indiscernible chain $(\bar a_i)_{i<\omega}$ by Ramsey and compactness. Lemma~\ref{lem:common} gives a finite base $C$ (parameters and constant coordinates) and disjoint blocks $A_i$ with coordinate isometries over $C$, since all integer thresholds are named. The blocks are nonempty by irreflexivity. The space $C\cup A_0\cup A_1$ belongs to $\mathcal A$.

Use the successive shortest-path amalgamation construction of Lemma~\ref{lem:end} with $e=1$, $r=N$ and $m=N+1$. By (2), choose a model $D\models S$ in which the resulting finite chain amalgam is realized isometrically. Write $\bar c'$ for the images of the original parameters and $\bar t_i$ for the tuples obtained from the $i$th block using the original coordinate patterns (including all repeated and constant positions). The full quantifier-free $P_n^E$-type of $\bar c'$ equals that of $\bar c$, because the construction preserves $C$ exactly. By (1) their complete types in $S$ agree, and hence $D\models G(\bar c')$.

Each consecutive piece preserves the full distance and equality pattern of $(\bar a_0,\bar a_1,\bar c)$, so $D\models\theta(\bar t_i,\bar t_{i+1};\bar c')$, and therefore also $\rho(\bar t_i,\bar t_{i+1};\bar c')$. Transitivity gives $\rho(\bar t_0,\bar t_m;\bar c')$. The endpoint swap of Lemma~\ref{lem:end} fixes $C$ and exchanges corresponding endpoint coordinates, preserving all thresholds used in $\theta$. It follows that $D\models\theta(\bar t_m,\bar t_0;\bar c')$, hence $D\models\rho(\bar t_m,\bar t_0;\bar c')$. Transitivity now contradicts irreflexivity. This proves the claim.
\end{proof}

For example, Adler's single-relation generic structure satisfies both hypotheses. Lemma~\ref{lem:composition} gives $R_n=(R_1)^n$ in its generic theory; by monotonicity this is also the predicate for paths of positive length at most $n$. Thus its definitional distance expansion is the integer-valued generic theory, which eliminates quantifiers by Theorem~\ref{thm:cut-qe}. Every finite directed integer-valued space embeds in the generic structure by (U), and every finite induced ambient path space in a model is isometric to a member of the corresponding finite-distance class. Lemma~\ref{lem:amalg} then supplies condition (2). Hence the proposition recovers NSOP for Adler's graph theory, already obtained from Corollary~\ref{cor:adler}; the example illustrates how the distance-sensitive hypothesis is checked rather than providing a new NSOP conclusion. The proposition is only a sufficient criterion for the graph theory: it makes no assertion about unrelated predicates in an ambient expansion.

Existential closedness among all acyclic digraphs, with ordinary induced-graph embeddings, is not a substitute for the distance-sensitive genericity used here. In such a graph, any two distinct vertices are comparable by reachability (otherwise either of the two opposite two-edge paths could be freely adjoined), and every existing reachability relation has a two-edge witness. Thus $\exists z(E(x,z)\land E(z,y))$ defines reachability on distinct vertices, a strict linear order; the theory has SOP. Our genericity instead preserves all finite distances and their negative threshold information, so this comparison does not apply to the present amalgamation class.

\subsection{Translation stabilizers and the group boundary test}
\begin{corollary}[Translation-stabilizer criterion]\label{cor:stabilizer}
The theory $T_F$ is NSOP if and only if $I\Rightarrow I=\varnothing$ for every nonempty $I\in\mathcal C_F$. Equivalently, SOP holds if and only if some generated nonempty cut $I$ admits a positive $u$ with $u\oplus I\subseteq I$.
\end{corollary}
\begin{proof}
The cut $I\Rightarrow I$ is additive: if $u,v$ belong to it and $x\in I$, then $(x\oplus u)\oplus v\in I$. Conversely if $I$ is additive, $I\subseteq I\Rightarrow I$. Apply Theorem~\ref{thm:general-sop}, noting that the self-residual is itself generated.
\end{proof}
For instance, in $R=\{0,\epsilon\}\cup\mathbb N_{\geq1}$ with $0<\epsilon<1$, $\epsilon\oplus\epsilon=\epsilon$, $\epsilon\oplus n=n$ and ordinary addition on positive integers, $I_1\Rightarrow I_1=\{\epsilon\}$. Thus the single-threshold reduct at $1$ has SOP although the multiples of $1$ never stabilize.

\begin{proposition}[A sufficient group boundary test]\label{prop:boundary}
Suppose $R$ is an ordered additive submonoid of a linearly ordered abelian group $G$. Let $S$ consist of all finite sums of members of $F$, including the empty sum $0$. If every positive difference $b-a$ with $a,b\in S$ belongs to $R$, then $T_F$ is NSOP.
\end{proposition}
\begin{proof}
The positive differences form the positive part of the subgroup $S-S$, hence are closed under sums and positive differences. By induction all nonempty generated cuts are principal with radii in this set: $I_h*I_k=I_{h+k}$, and $I_h\Rightarrow I_k$ is empty for $k\leq h$ and is $I_{k-h}$ otherwise. No such principal cut is additive, since $2h>h$. Theorem~\ref{thm:general-sop} applies.
\end{proof}
The converse fails: for $R=\langle2,5\rangle\subseteq\mathbb N_0$ and $F=\{2,5\}$, the difference $5-2=3$ is missing and $I_2\Rightarrow I_5=\{2\}$, but the Archimedean growth criterion in Corollary~\ref{cor:cut-consequences} gives NSOP.

Even testing whether a single residual of principal cuts of sums is additive is insufficient. In lexicographic $\mathbb N_0^2$ take $F=\{(2,0),(0,1)\}$. Sums have even first coordinate. A nonempty residual of two such principal cuts is either principal of positive radius (when the group difference belongs to $R$), or is $\{u\in R^+:u_1<2p\}$ for an integer $p\geq1$ (when the difference is $(2p,-q)$ with $q>0$). Neither is additive: in the latter case $(2p-1,0)$ doubles out of the cut. But $J=I_{(0,1)}\Rightarrow I_{(2,0)}$ is the cut $u_1<2$, and $J\Rightarrow J=\{(0,n):n\geq1\}$ is additive. Hence SOP holds. This also explains why iterated residuals, rather than merely missing group differences, matter.

\subsection{Type-definable orders at infinitesimal distances}
\begin{proposition}\label{prop:infinitesimal-order}
Suppose that for every $a\in R^+$ there is $b\in R^+$ with $b\oplus b\leq a$. In the full threshold theory the partial type
\[
 \pi(x,y)=\{R_r(x,y):r\in R^+\}
\]
defines a strict partial order with an infinite chain in a sufficiently saturated model.
\end{proposition}
\begin{proof}
Each relation $R_r(x,y)$ includes the condition $x\ne y$; hence $\pi$ is irreflexive. Asymmetry follows from directedness. If $\pi(x,y)$ and $\pi(y,z)$ hold, fix any $a>0$ and choose $b>0$ with $2b\leq a$. Weighted transitivity gives $R_{2b}(x,z)$ and hence $R_a(x,z).$ For finite satisfiability of the chain type, let $r_0$ be the least threshold occurring in the finite subset under consideration. On its finitely many vertices, assign distance $r_0$ to every forward pair and $\infty$ to every reverse pair. Every required threshold relation then holds, and the triangle inequalities follow from monotonicity and $r_0\leq r_0\oplus r_0$. Thus every finite subset is realized in a finite directed space; (U) and compactness give the required infinite chain.
\end{proof}
In particular, a dense countable subgroup of the reals satisfies the hypothesis. Its full generic theory is NSOP by Corollary~\ref{cor:cut-consequences}, but has a type-definable strict order. This does not assert that the order is definable or that it survives in every threshold reduct. It distinguishes the present first-order classification from Adler's type-definable partial-order obstruction to elimination of hyperimaginaries: a theory with the partial order property cannot eliminate hyperimaginaries \cite[slides 77--82 and 137--141]{Adler}. Thus these dense full theories do not eliminate hyperimaginaries. No converse or general classification of hyperimaginaries is claimed.

\subsection{Further questions}
The generated-cut criterion is an algebraic necessary and sufficient condition for the generic threshold theories. Proposition~\ref{prop:lex-decision} gives an exact decision criterion for every finite-dimensional lexicographic orthant $\N_0^k$ with $k\geq2$; finite monoids given by tables can be decided by finite cut closure, and ordered abelian group cones always yield NSOP. Beyond these cases it is natural to ask for simpler intrinsic monoid-theoretic descriptions of when a nonempty additive cut belongs to $\mathcal C_F$, and for effective procedures in concrete finitely presented ordered monoids. The group-boundary proposition gives a sufficient test in the cancellative setting, while the lexicographic examples show that its converse fails. The bounded-rank approximation and relative non-finite axiomatizability results proved above cover the stated finite-initial-segment and real additive settings; their analogues for arbitrary NSOP cut expansions remain open here. For non-Archimedean group cones, the unrestricted theorem establishes NSOP but does not imply the real-additive finite truncation results. Since every nonempty threshold reduct considered here has FFSOP, it has $\mathrm{SOP}_3$ and hence is maximal in Keisler's order by Shelah's theorem \cite[Theorem 2.9]{ShelahUnstable}. Thus Keisler's order does not distinguish these theories. Finer invariants, such as the burden of specific partial types, may provide further distinctions. The locality theorem and commensurability result of Subsection~\ref{sec:additive} also suggest studying noncommensurable sets of thresholds. The infinitesimal construction settles one natural dense case, but the classification does not settle arbitrary type-definable orders or elimination of hyperimaginaries.

\section*{Declaration on the use of AI}
This paper grew out of an extensive research collaboration between the author and ChatGPT (OpenAI), which began during the reconstruction of Adler's example developed in the author's earlier manuscript \cite{KhanakiAdler}. That initial collaboration subsequently evolved into the broader investigation undertaken here, leading to the generalization of the reconstructed example and the development of the present classification of directed distance monoids. The collaboration involved substantive work on the formulation of research questions, the development of mathematical arguments and proofs, the exploration of examples and counterexamples, and the organization and revision of the exposition. The author provided the intellectual direction, determined the research objectives, and assumes full responsibility for the independent verification of all statements, proofs and references, and for the accuracy and integrity of the final manuscript. ChatGPT (OpenAI) was used as a collaborative research and writing assistant in 2026.


\begin{thebibliography}{99}
\bibitem{Adler} H. Adler, \emph{Strict orders prohibit elimination of hyperimaginaries}, lecture slides, 3 November 2008, especially slides 11--16, 77--82 and 137--141. \url{https://www.ub.edu/modeltheory/modnet/slides/adler.pdf}.
\bibitem{AdlerUnpublished} H. Adler, \emph{Around the strong order property and mock simplicity}, unpublished note, 2008 (bibliographic information from \cite[reference 3]{ConantThesis}; text not available for comparison).
\bibitem{Chernikov} A. Chernikov, \emph{Theories without the tree property of the second kind}, Ann. Pure Appl. Logic \textbf{165} (2014), no.~2, 695--723. \url{https://arxiv.org/abs/1204.0832}.
\bibitem{ConantDist} G. Conant, \emph{Distance structures for generalized metric spaces}, Ann. Pure Appl. Logic \textbf{168} (2017), no.~3, 622--650. \url{https://arxiv.org/abs/1502.05002}.
\bibitem{ConantNeo} G. Conant, \emph{Neostability in countable homogeneous metric spaces}, Ann. Pure Appl. Logic \textbf{168} (2017), no.~7, 1442--1471. \url{https://arxiv.org/abs/1504.02427}.
\bibitem{ConantThesis} G. Conant, \emph{Model Theory and Combinatorics of Homogeneous Metric Spaces}, Ph.D. thesis, University of Illinois at Chicago, 2015. \url{https://homepages.math.uic.edu/~gconant/Math/conant_thesis.pdf}.
\bibitem{DelhommeLaflammePouzetSauer} C. Delhomm\'e, C. Laflamme, M. Pouzet and N. Sauer, \emph{Divisibility of countable metric spaces}, European J. Combin. \textbf{28} (2007), no.~6, 1746--1769. \url{https://doi.org/10.1016/j.ejc.2006.06.024}.
\bibitem{Dickson} L. E. Dickson, \emph{Finiteness of the odd perfect and primitive abundant numbers with $n$ distinct prime factors}, Amer. J. Math. \textbf{35} (1913), no.~4, 413--422. \url{https://doi.org/10.2307/2370405}.
\bibitem{Fraisse} R. Fra\"iss\'e, \emph{Theory of Relations}, revised ed., Studies in Logic and the Foundations of Mathematics, vol.~145, North-Holland, 2000.
\bibitem{Hanson} J. E. Hanson, \emph{Is there an NSOP theory with FFSOP?}, MathOverflow, question 385041, 26 February 2021. \url{https://mathoverflow.net/questions/385041/is-there-an-nsop-theory-with-ffsop}.
\bibitem{HubickaKonecnyNesetril} J. Hubi\v{c}ka, M. Kone\v{c}n\'y and J. Ne\v{s}et\v{r}il, \emph{Conant's generalised metric spaces are Ramsey}, Contrib. Discrete Math. \textbf{16} (2021), no.~2, 46--70. \url{https://doi.org/10.55016/ojs/cdm.v16i2.71726}.
\bibitem{KhanakiAdler} K. Khanaki, \emph{Adler's NSOP Theory with FFSOP: A Self-Contained Exposition}, arXiv:2612.32058, 2026. \url{https://arxiv.org/abs/2612.32058}.
\bibitem{ShelahUnstable} S. Shelah, \emph{Toward classifying unstable theories}, Ann. Pure Appl. Logic \textbf{80} (1996), no.~3, 229--255. \url{https://doi.org/10.1016/0168-0072(95)00066-6}.
\bibitem{Simon} P. Simon, \emph{A Guide to NIP Theories}, Lecture Notes in Logic, vol.~44, Cambridge University Press, 2015. Author's online version: \url{https://www.normalesup.org/~simon/NIP_guide.pdf}.
\bibitem{TentZiegler} K. Tent and M. Ziegler, \emph{A Course in Model Theory}, Lecture Notes in Logic, vol.~40, Cambridge University Press, 2012.
\end{thebibliography}
\end{document}